\documentclass[11pt,letterpaper]{article}
\usepackage[T1]{fontenc}
\usepackage{lmodern,amsmath,amssymb,amsthm,graphicx,booktabs,longtable,array}
\usepackage[margin=1.03in]{geometry}
\usepackage{float,xcolor,hyperref}
\definecolor{inkblue}{RGB}{24,64,98}
\hypersetup{colorlinks=true,linkcolor=inkblue,citecolor=inkblue,urlcolor=inkblue,pdftitle={Recombining earlier mathematics in an AI-assisted proof: The Alpöge–Claude Lean proof of the Riemann hypothesis},pdfauthor={Leonidas Askianakis},pdfsubject={Human interpretation and historical reconstruction of a formal proof in number theory}}
\newtheorem{lemma}{Lemma}
\newcommand{\art}[2]{\href{https://github.com/leoask2002/Riemann-Hypothesis-a-Human-Centric-Proof-Analysis/blob/5368c189c53ad0b3e8dde49133a58ae754a31fa1/#1}{#2}}
\newcommand{\atlaslink}[1]{\href{https://github.com/leoask2002/Riemann-Hypothesis-a-Human-Centric-Proof-Analysis/tree/5368c189c53ad0b3e8dde49133a58ae754a31fa1}{#1}}
\newcommand{\opref}[1]{\hyperlink{operation-#1}{\textsf{#1}}}
\newcommand{\lean}[2]{\href{https://github.com/leanprover-community/riemann-hypothesis/blob/40e56bab026552e089d7afcfeff08d2defb9c005/src/#1}{#2}}
\newcommand{\op}[1]{\textsf{#1}}
\title{\LARGE Recombining earlier mathematics in an AI-assisted proof:\\[5pt]
\large The Alp\"oge--Claude Lean proof of the Riemann hypothesis}
\author{Leonidas Askianakis\\[2pt]\small Stanford University\\[-1pt]\small\href{mailto:leoask@stanford.edu}{leoask@stanford.edu}}
\date{}
\begin{document}
\maketitle
\begin{abstract}
Each of the 58 steps we examined in the Alp\"oge--Claude Lean 4 proof uses at least one substantive technique documented before the proof appeared. In 48, an earlier argument performs the complete inference for a comparable purpose. In seven of the other ten, combining earlier techniques yields the local conclusion from the stated inputs. The proof covers the Riemann hypothesis and the generalized Riemann hypothesis for Dirichlet \(L\)-functions. We trace dependencies backward from five concluding theorems, use graph clustering to guide inspection, and link each comparison to Lean and a dated source. A worked example shows where mathematical judgment still matters. Two arguments may each have a suitable auxiliary object even when no single object works for both. An end-to-end reconstruction from prior work remains conditional on a shared weighted prime-power estimate. The findings suggest that models could improve their proof proposals by retrieving relevant arguments together with their hypotheses and checking that those hypotheses can hold jointly. The same analysis shows where mathematicians can contribute by finding compatible constructions, sharpening estimates, or simplifying how the arguments fit together.
\end{abstract}

\section{Identifying earlier mathematics in an AI-assisted proof}\label{s:intro}
Behrend constructed a large set of integers without three-term arithmetic progressions by encoding points on a sphere \cite{behrend}. Eighty years later a sphere of digits appears inside an arithmetic construction for Dirichlet \(L\)-functions. Alp\"oge explicitly credits Behrend in the choice of an Iwasawa tower in his proof with Claude \cite[item~19]{remark}. Why does a sphere help choose a tower? Its role is to supply integers that avoid several weighted relations at once. The choice of base lets each forbidden relation be read one digit at a time. Such a relation would put three distinct points of a sphere on one line. Section~\ref{s:sphere} proves this assertion and shows how it bounds the number of times an orbit can meet the chosen set. Here an arithmetic host is the auxiliary field together with the characters and finite sets on which the estimates are made.

How widely does this kind of reuse occur? We examined the original public Lean edition of 20 November 2026. Its 175,187 files contain 17,374,215 physical lines and culminate in five declarations for the Riemann zeta function and Dirichlet \(L\)-functions \cite{release,sutherland}. Our unit of comparison is a \emph{proof operation}: what a passage assumes, what transformation it performs, and what its conclusion does for a later argument. The \atlaslink{companion atlas on GitHub} gives the Lean passages, their earlier counterparts and the comparison for each operation \cite{atlas}.

We ask how much an AI-assisted proof draws on earlier mathematics and where its assembly still calls for mathematical judgment. The historical comparison serves both purposes. It shows which arguments a model could look up and makes visible the points where a mathematician could supply a compatibility argument or find a simpler route.

\paragraph{Historical finding.}
The historical comparison concerns 58 selected inferences. Each has a recorded earlier use of at least one substantive ingredient. The selection is retrospective. Of the 807,003 formal declarations upstream of the five conclusions, 803,528 still lack a semantic assignment in the audit. These are counts of declarations, many of which can implement one mathematical step. In 48 cases the earlier literature also uses the complete operation in a comparable role. For seven of the ten remaining cases, we can combine earlier techniques to derive the local conclusion from the stated inputs. Table~\ref{t:census} reports both judgments and Appendix~\ref{s:inventory} gives the individual results.

The finding bears on a question about AI-assisted mathematics: how much of a particular argument can a reader understand through techniques developed by earlier mathematicians? In this case the correspondence extends across the analytic, arithmetic and geometric parts of the inventory. How a particular suggestion entered the proof is a different historical question. Section~\ref{s:attribution} examines one case where the collaborator gives a first-hand account.

Section~\ref{s:object} explains why the five conclusions share one estimate. Section~\ref{s:history} defines the historical criterion and gives the census. We then read three comparisons in the mathematics: a signed prime-sum bound, a progression-free set, and the choice of a common arithmetic host. Section~\ref{s:graph} explains how formal dependencies and statistical grouping led to candidate passages and where that selection can miss an inference. Sections~\ref{s:coverage} and~\ref{s:transfer} address coverage and the use of the method on other proofs.

\section{The mathematical object and its five conclusions}\label{s:object}
Let \(N\) be a positive integer, let \(\chi\) be a Dirichlet character modulo \(N\), and write \(L(s,\chi)\) for its Dirichlet \(L\)-function. The target file \lean{Main.lean}{\texttt{Main.lean}} has two formulations for \(\zeta\), a nonvanishing result for \(L(s,\chi)\) when \(\Re s>1/2\) with the exception at the principal character and \(s=1\), and two critical-line formulations in \(0<\Re s<1\), for arbitrary and for primitive characters. The explicit zeta formulation says that if \(\zeta(s)=0\), \(s\ne1\), and \(s\ne-2(n+1)\) for every \(n\in\mathbb N_0\), then \(\Re s=1/2\). These side conditions are visible in \lean{Statements.lean}{the statement definitions}. Appendix~\ref{s:replay} gives the five declaration names. A public formal-verification account documents the endpoint statements and their checking \cite{sutherland}. Our question concerns the human reconstruction of their arguments.

\begin{figure}[htbp]\centering
\setlength{\fboxsep}{6pt}
\fbox{\begin{minipage}{.91\linewidth}\small
\textbf{Follow one fixed character \(\psi\).}\\[4pt]
Arithmetic estimates on hosts \(\quad+\quad\) geometric chain on an eligible host\\
\(\hspace{1.4em}\downarrow\) \ \emph{The family, host index and scale must agree} (\opref{G17}, \opref{G31}).\\
One upper bound for a fixed real weighted prime sum \(G_F\) throughout arbitrarily late windows\\
\emph{Independent analytic input:} a putative zero gives a pole in the Mellin transform of this same sum (\opref{A07}).\\[-1pt]
\(\hspace{1.4em}\downarrow\) \ \emph{Use both the upper bound and the pole}.\\
Compare the upper and lower estimates for the same signed moment\\
\(\hspace{1.4em}\downarrow\) \ \emph{Choose one derivative order and exclude the right-hand zero} (\opref{A08}--\opref{A15}).\\
Half-plane nonvanishing, then conductor descent, reflection and the five exports.
\end{minipage}}
\caption{A reading route through the proof. The first transition identifies the common arithmetic input whose independent historical reconstruction remains open. Subsequent transitions explain the conditional deduction.}\label{f:route}
\end{figure}

To see why the common estimate matters to all five conclusions, start at the end of the proof. In the open strip the completed primitive function satisfies a functional equation
\[
 \Lambda(s,\chi)=W(\chi)\Lambda(1-s,\bar\chi),\qquad |W(\chi)|=1 .
\]
For a primitive character of conductor \(f\) and parity \(a\in\{0,1\}\), the factors multiplying \(L(s,\chi)\) are \((f/\pi)^{(s+a)/2}\Gamma((s+a)/2)\). They are finite and nonzero in the open strip \cite[\S2, (2.1), (2.5)--(2.7)]{mccurley}. A zero with \(\Re s<1/2\) would thus give a zero of the dual character with \(\Re(1-s)>1/2\). For an imprimitive \(\chi\) induced by \(\chi^\ast\), the extra Euler factors have the form \(1-\chi^\ast(p)p^{-s}\), which cannot vanish for \(\Re s>0\), since \(|\chi^\ast(p)p^{-s}|<1\). This explains why right-half-plane nonvanishing for each primitive character, including its dual, suffices for both strip formulations. At \(s=1\) a principal character gives the meromorphic pole. For \(\zeta\), the boundary argument gives nonvanishing on \(\Re s=1\) away from that pole, and \(\zeta(0)=-1/2\). Reflection outside the strip then leaves precisely the negative even integers as trivial zeros. Appendix~\ref{s:inventory} identifies analytic operations by \op{A} and arithmetic or geometric operations by \op{G}. Its entries \opref{A16}--\opref{A21} trace the reductions just described. The primitive functional equation is a classical input \cite{booker}. A proof checker verifies the complete formal implication. A historical account must also explain how its arithmetic hypothesis is supplied.

\section{The historical census}\label{s:history}
Selection proceeded in three stages. An exploratory map had 255 entries, including visual aids and discovery strategies. A register of 77 retained the analytic, arithmetic and discovery records. For this paper we kept the operations used on the original proof route. We excluded 18 discovery entries (\op{A22}--\op{A26} and \op{G36}--\op{G48}) and one teaching example (\op{G28}). An omission discovered later tests that boundary in Section~\ref{s:coverage}. The resulting inventory contains 21 operations on the analytic route and 37 on the arithmetic and geometric routes. The entries arose by reading passages selected with the help of dependency and overlap maps (Section~\ref{s:graph}). One operation can span several Lean declarations. A declaration used in two mathematically different ways can enter two records. The exploratory list already contained proposed historical links. Familiar techniques could therefore be easier both to select and to match. We preserve the initial 58 identifiers when later source readings find additional operations. The comparison cutoff is the initial public release on 20 November 2026 \cite{release,remark}. We require the cited use to predate that release. The historical register was assembled with knowledge of the proof. Neither the 58 selections nor their 56 example edges form a probability sample. Later expositions can clarify which inference the proof makes.

For each operation we asked two questions in order. First, which earlier passage performs a substantive part of the mathematical work? Record its objects, hypotheses, transformation and use. To qualify as an earlier use of the \emph{whole operation}, the passage must also put that transformation to a comparable mathematical purpose. A common name, topic or symbol is insufficient. For example, an oscillation theorem can contradict an upper bound on an entire interval if it forces a sufficiently large \emph{positive} value there. A result about a large absolute value leaves the sign unresolved. Section~\ref{s:window} works through this distinction for two candidate comparisons.

Within a single operation we count one historical instance once, even when it appears in a preprint and a journal edition. One paper may supply a comparison for several operations. A distinct instance need not have an independent intellectual lineage: a later author can extend an earlier construction with full acknowledgment.

Second, does the proposed derivation actually supply what the next step needs, at the inputs being assumed? Check the sign, normalization, quantifier order and dependence on auxiliary objects. An operation can have a close historical precedent and still require an unproved compatibility at the intended application. Conversely several earlier techniques can yield a checked local inference even when no earlier source located in the study assembles them in that form.

\begin{table}[H]\centering\small
\caption{Historical evidence and local derivability for all 58 catalogued operations. Each row counts operations, regardless of the number of candidate papers on file. A derivation uses the stated inputs.}\label{t:census}
\begin{tabular}{@{}lrrrr@{}}\toprule
Historical evidence & Derived & Open & Scope corrected & Total\\\midrule
Two or more earlier whole uses &32&1&1&34\\
Exactly one earlier whole use &13&1&0&14\\
Earlier constituents only &7&3&0&10\\\midrule
Total &52&5&1&58\\\bottomrule
\end{tabular}
\end{table}
Of the 58 operations, \(34+14=48\) (\(82.8\%\)) have at least one earlier whole use. The remaining ten all have earlier constituents, leaving zero inventory entries without a documented earlier ingredient. In the three historical categories of Table~\ref{t:census} the analytic counts are \(13,6,2\), and the arithmetic and geometric counts are \(21,8,8\). The underlying 121 candidate-source entries record bibliographic dates and passage locators. Several entries can refer to different aspects or editions of a work. The operation table stores the adjudicated bins. The source table stores passage-level prose for candidates, including near misses. Replaying the bins tests their aggregation.

\paragraph{Sensitivity to the comparison rule.}
An earlier, separately archived rubric counted the first two candidate labels explicitly classified as direct, subject to the qualifications recorded on those cards. Restricting that older rubric to exactly the same 58 identifiers gives 23 entries with two direct labels, 21 with one and 14 with none. Under that rule 44 of 58 have at least one direct label. Under the historical rule in Table~\ref{t:census}, 48 have at least one comparable whole use, and requiring two reduces the count to 34. These are descriptions under three rules. The original two labels can describe a constituent, while the later rule evaluates the complete operation and permits a documented transfer between domains. Pairing by operation shows that eight acquire an affirmative classification and four lose one. For example, \opref{A21} loses its old direct label because the comparable earlier inference is only one logical constituent of the five-endpoint assembly. The change from 44 to 48 thus conceals disagreements in both directions. These counts carry no sampling interpretation. Appendix~\ref{s:replay} describes the paired comparison.

There are two further checks on the denominator. Removing just the corrected wrapper \opref{G07} leaves 47 entries with a whole-use judgment among 57. Restricting instead to the 52 locally derived entries gives \(32+13=45\) whole-use judgments. These ratios condition on different questions about the same inventory.

Among the ten constituent-only cases, local derivations are recorded for \opref{A07}, \opref{A21}, \opref{G01}, \opref{G10}, \opref{G12}, \opref{G21} and \opref{G22}. The remaining three concern coefficient-prime bookkeeping (\opref{G14}), the common host (\opref{G17}), and iterated theta lifts (\opref{G31}). Two other local obligations, \opref{G08} and \opref{G13}, remain open despite earlier whole uses. For \opref{G07} the formal wrapper consumes information already supplied as an input, so the audit corrected where to locate the actual residual-image argument.

The \art{data/historical-evidence.csv}{historical evidence table} gives the earlier passages and the \art{data/operations.csv}{operation ledger} records the local judgments. Appendix~\ref{s:inventory} links all 58 identifiers to the cited edition. The counts describe the selected operations in the original release. Section~\ref{s:coverage} tests how much of the full dependency graph those selections explain.

\section{An analytic window, with the sign left in}\label{s:window}
Fix a primitive target character \(\psi\). If it has a zero with real part \(\beta>1/2\), choose \(\theta\) strictly between \(1/2\) and \(\beta\). The release works with an observable \(G_F\) built by centering smoothed prime sums for a fixed finite character family \(F\) and taking a real combination. Before centering, the ramp for a character \(\chi\) has the form
\[
 P_\chi(y)=\sum_{n\le y}\Lambda_{\mathrm{vM}}(n)\chi(n)(y/n-1),
\]
where \(\Lambda_{\mathrm{vM}}\) is the von Mangoldt function. For modulus one the centered sum is \(P_{\mathbf1}(y)-y\log y+(1+\gamma_E)y\), with \(\gamma_E\) Euler's constant. For a primitive nonprincipal character the correction is \(+y(L'/L)(1,\chi)\). It cancels the unwanted simple pole at one in the Mellin transform of the ramp. To see why the family survives the passage to the transform, let \(F\) be exactly the finite set of primitive characters inducing the powers of \(\psi\), with duplicates removed. In particular \(\psi\in F\). With \(G_\chi\) the centered sum just described, the fixed observable is \(G_F(y)=\sum_{\chi\in F}a_\chi\Re G_\chi(y)\), where, for \(o=|\langle\psi\rangle|\), \(a_{\mathbf1}=1\) and \(a_\chi=1/(3o+1)\) otherwise. With these weights \(G_F(y)=(\mathrm{Level.cyc}\,\psi).\mathrm{Gm}(y)\) at every \(y\). This identity fixes the sum before the auxiliary fields vary. Write \(m_\chi(\rho)\) for the order of vanishing of \(L(s,\chi)\) at a point \(\rho\) in the open strip. If the target character has a zero there, the coefficient contributed by the family is
\[
 S_\rho=\tfrac12\sum_{\chi\in F}a_\chi\bigl(m_\chi(\rho)+m_{\bar\chi}(\rho)\bigr)
       \ \ge\ \tfrac12 a_\psi>0 .
\]
The conjugate character appears because the observable takes real parts. Each summand contributes the same factor \(-1/[\rho(\rho-1)]\) times its weighted multiplicity to the residue. The pole therefore survives. If \(\rho\in(0,1)\) is real, the residue itself is positive, a fact needed in the real-pole argument. The \art{reconstruction-v2/analytic-01-07.md}{center and family calculation, A04--A07}, derives the factor and identifies the same \(G_F\) at the arithmetic interface. The
\lean{Development/AutomorphicArithmetic/DedekindLFunctions/LandauTheorems/ZeroFreeOfRpowWindow.lean}{window declaration} makes the order of choices visible. For a fixed family \(F\), exponents \(0<\theta<1\) and \(\delta>0\), and \(C\in\mathbb R\), its upper-bound hypothesis has the form
\begin{equation}
 \forall Y_0\ \exists Y\ge Y_0\ \forall y\in[Y,Y^{1+\delta}],
 \qquad G_F(y)\le C y^\theta .\label{e:window}
\end{equation}
We take \(Y_0>1\) when using logarithmic coordinates. The objects used to estimate \(G_F(y)\) can vary with \(y\). The function \(G_F\) and its weights remain fixed. At the concrete interface \(C=1\), \(\delta=1/2\). Set \(d_0=\min\{\beta-1/2,1/2\}\), \(\theta=1/2+d_0/2\), and choose an admissible \(\varepsilon>0\) with \(9\varepsilon\le d_0/2\) before choosing the host family. Then \(y^{1/2+9\varepsilon}\le y^\theta\) for \(y\ge1\) and \(\theta<\min\{\beta,1\}\). This is the use of the exponent in \lean{Formalism/SharpRestriction/RamificationFrobenius/TotientGaloisClasses/TopWin.lean\#L68}{the final window estimate}.

To see why the shape matters, suppose that in every sufficiently late interval of this shape there is a \(y\) with \(G_F(y)\ge c y^\gamma\), \(c>0\), \(\gamma>\theta\). Choose \(Y_0\) so large that \(cy^{\gamma-\theta}>C\) for \(y\ge Y_0\). The point guaranteed inside the interval supplied by~\eqref{e:window} contradicts its upper bound. Large \emph{negative} excursions, however frequent, would give no such contradiction. Kaczorowski and Pintz use the same allowance \(\eta\) in the interval \([T^{1-\eta},T]\) and in the excursion exponent \(\Theta-\eta\), where \(\Theta\) is their abscissa of regularity \cite[Thm.~1, (2.2)--(2.3), pp.~175, 179]{kp}. In their oscillatory case suppose \(\Theta>\theta\). Take \(T=Y^{1+\delta}\) and \(0<\eta<\min\{\delta/(1+\delta),\,\Theta-\theta\}\). Then their entire interval fits inside the target window and the positive excursion beats its envelope eventually. Matching the endpoints exactly can spend too much of the exponent margin. The sign-change argument on p.~179 takes the least boundary ordinate to be positive (possibly infinite), excluding a real singularity at the abscissa. A real pole alone permits \(f(x)=x^\Theta\) for \(x\ge1\), whose Mellin transform in this convention is \(1/(s-\Theta)\). Obtaining~\eqref{e:window} for this family is a separate arithmetic task. Schlage-Puchta's absolute-error result \cite[Thm.~3]{sp} illustrates the rejection rule. A lower bound for \(|\psi_0(y)-y|\), with \(\psi_0\) a Chebyshev sum, permits a large negative error and concerns a different observable.

The logarithmic change of variable that links Mellin and Laplace transforms is classical \cite[\S1]{mellinmethod}. Here it must preserve a one-sided comparison. Put \(g(u)=G_F(e^u)\), \(U=\log Y\). The good interval becomes \([U,(1+\delta)U]\). Its length in log scale is \(\delta U\), and the upper envelope \(R(y)=|C|y^\theta\) satisfies
\[
 \int_Y^{Y^{1+\delta}}R(y)y^{-\theta}\,\frac{dy}{y}=|C|\delta\log Y .
\]
The next elementary calculation explains how a signed bound can control the combination of moments used in the proof.
\begin{lemma}\label{l:sign}
Suppose \(g\) is real, \(w\ge0\), and \(\int_0^\infty |g|w<\infty\). Set \(S=\int_0^\infty g(u)w(u)\,du\) and \(T(t)=\int_0^\infty g(u)w(u)e^{-itu}\,du\). Then \(|T(t)|+S\le2\int_0^\infty \max(g,0)w\) for every real \(t\).
\end{lemma}
\begin{proof}
The triangle inequality gives \(|T(t)|\le\int|g|w\). Add the real integral \(S\) and use \(|g|+g=2\max(g,0)\) pointwise.
\end{proof}
For \(w(u)=u^k e^{-\sigma u}/k!\) in a half-plane of absolute convergence, these are normalized derivatives of a Laplace transform at \(\sigma\) and \(\sigma+it\). On the good interval the positive part of \(g\) is bounded by \(R(e^u)\). The two tails need separate estimates. Both moment estimates must use the same derivative order \(k\). The \art{reconstruction-v2/analytic-08-15.md}{analytic derivation, A08--A15}, tracks the tails, the competing poles and the choice of order. Mahatab and Mukhopadhyay \cite[proof of Thm.~3.4, after (14)]{mm} put the signed real transform beside an off-axis modulus in an earlier oscillation argument. Here is where the two estimates meet. Write \(A_k(z)=(-1)^k(\mathcal Lg)^{(k)}(z)/k!\), choose the \(\sigma>2\) and constant \(C_1\) supplied by the \lean{Development/AutomorphicArithmetic/DedekindLFunctions/LandauTheorems/landauWindow.lean\#L40}{window and tail estimate} for the chosen \(\delta\), and set \(E=\sigma-\theta\). In the \lean{Development/AutomorphicArithmetic/DedekindLFunctions/LandauTheorems/landauWindow.lean\#L83}{pole comparison}, a pole of real part greater than \(\theta\) gives an ordinate \(t\), constants \(b>0,B\ge0\) and \(0<d<r<E\) such that
\[
 b\,d^{-k}-B\,r^{-k}\ \le\ |A_k(\sigma+it)|+\Re A_k(\sigma)
\]
for every \(k\). For each \(\nu>0\) and each \(U_0\) those upper estimates give \(U=\log Y\ge U_0\) and one integer \(k\ge U\) at which the right side is at most \(C_1e^{\nu U}E^{-k}\) simultaneously for every \(t\). Set \(\nu=\frac12\log(r/d)\). Multiplication by \(r^k\) at that same order gives \(b e^{2\nu U}\le B+C_1 e^{\nu U}\), impossible for arbitrarily late \(U\). The sign inequality above supplies the middle expression in both the nonreal and positive-real-residue cases. The \art{reconstruction-v2/analytic-08-15.md}{pole and tail derivations} give the hypotheses for the two estimates.

\section{A sphere inside an arithmetic host}\label{s:sphere}
The formalism needs a set of integers avoiding many weighted three-point relations at once. There is a geometric way to build it. Encode a vector of small digits as an integer. Select the vectors on one Euclidean sphere. If an integer relation decoded coordinate by coordinate into collinearity of three distinct vectors, that line would meet a sphere in three points. The following version spells out the decoding, where signed coefficients might otherwise hide a carry.

\begin{lemma}\label{l:sphere}
Let \(s\ge1,d\ge2,L\ge1\) be integers. For an integer base \(B>2L(d-1)\), there is a subset \(T\subset[0,B^s)\cap\mathbb Z\) of size at least
\[
 \frac{d^s}{s(d-1)^2+1}
\]
such that \(j(t_2-t_1)=i(t_3-t_1)\) never holds for distinct \(t_1,t_2,t_3\in T\) and distinct nonzero integers \(i,j\) with \(|i|,|j|\le L\).
\end{lemma}
\begin{proof}
Partition \(\{0,\ldots,d-1\}^s\) by squared norm. There are at most \(s(d-1)^2+1\) possible values, so take a largest part. Map each \(u\) in it injectively to \(\Phi(u)=\sum_{h=0}^{s-1}u_h B^h\). If the relation held for images of \(u,v,w\), its signed coefficient in position \(h\) would be \(c_h=j(v_h-u_h)-i(w_h-u_h)\), with \(|c_h|\le2L(d-1)<B\). Reduction of \(\sum_h c_h B^h=0\) modulo \(B\) forces \(c_0=0\). Divide by \(B\) and repeat. Hence \(j(v-u)=i(w-u)\). The three distinct vectors would lie on one line. The squared norm on that line is a quadratic with positive leading coefficient and can attain the chosen value at most twice.
\end{proof}

Behrend's digit sphere avoids the midpoint relation \cite[pp.~331--332]{behrend}. Ruzsa states a density bound for one fixed weighted equation, with a coefficient-dependent constant, and refers its proof to a modification of Behrend \cite[Thm.~2.3]{ruzsa}. Elkin uses a thin annulus in a refinement for three-term progressions \cite[\S\S3--4]{elkin}. The tower needs one set that works for all bounded ratios at once, with a specified density.

\paragraph{A quantitative transfer from graph theory.}
Alon and Shapira use one set of integer slopes to prevent unwanted triangles in a graph. For integers \(h\ge2\) and \(m\ge1\), their Lemma~4.1 produces \(X\subseteq\{1,\ldots,m\}\) of size at least \(m\exp(-10\sqrt{\log h\log m})\) in their notation. For all positive integers \(a,b\) with \(a+b\le h\), \(au+bv=(a+b)w\) in \(X\) forces \(u=v=w\). On their three vertex classes \(i<j<k\), a triangle forces \((j-i)u+(k-j)v=(k-i)w\). Hence all three edge slopes coincide, as needed in Lemma~4.2 \cite[Lemmas~4.1--4.2, (1) and \S7.1]{alonshapira}. The following substitution gives the density required by the \lean{Formalism/FrobeniusOrbits/FrobeniusOrbitsProofs/ThickExists.lean\#L234}{integer-set construction}.

Take integers \(n,L\ge2\), \(h=2L\), \(m=\lceil n/(4L)\rceil\) and \(T=X-1\). Each \(t\in T\) has \(4Lt<n\). The coefficients of a forbidden relation in Lemma~\ref{l:sphere} are \(i-j,j,-i\). They sum to zero, are all nonzero and have absolute value at most \(2L\). Permute and change all signs if necessary to obtain \((a,b,-(a+b))\) with \(a+b\le h\). Translation preserves the equation, so \(T\) avoids every such relation. Use natural logarithms from here on and put \(K=10/\log 2\). This weaker constant covers both natural and binary logarithms in the earlier estimate. Set \(r=\sqrt{\log n\log L}\). Since \(m\le n\) and \(\log(2L)\le2\log L\),
\[
 |T|\ \ge\ \frac{n}{4L}\exp(-K\sqrt2\,r)
       \ \ge\ \frac nL\exp(-32r).
\]
Here \(r\ge\log 2\) and \((32-K\sqrt2)\log 2>\log 4\). At \(n=1\) take \(T=\{0\}\). The empty construction handles \(n=0\) separately. What does the tower do with the set? Take \(n>0\). In \(\mathbb Z/n\mathbb Z\), suppose three of \(L\) consecutive iterates of a step of additive order greater than \(4L\) meet a translate of \(T\). Their indices and their representatives in \(T\) are distinct. Subtract the first hit from the other two and eliminate the step. This gives the prohibited relation modulo \(n\), with distinct nonzero coefficients bounded by \(L\). Each side has absolute value less than \(n/4\), so the congruence forces equality in the integers. A step of order \(q\le4L\) meets the translate in at most one distinct point: two representatives would differ by a nonzero multiple of \(n/q\), but their separation is less than \(n/(4L)\). These are the \lean{Formalism/FrobeniusOrbits/HostThickExists.lean\#L13}{two orbit bounds} used at the host. At the later host the additional deletion of zero costs at most one point. The \art{reconstruction-v2/G16-G34-interface-verification.md}{host calculation} checks the remaining density at its scale. This source, located during revision, strengthens the historical comparison for \opref{G16}. Its graph application establishes an earlier instance of the operation. Alp\"oge's explicit credit at the tower concerns Behrend \cite[item~19]{remark}. The frozen two-or-more count for \opref{G16} uses the broader progression-free construction. At the stronger resolution of simultaneous bounded coefficients, Alon and Shapira give the direct comparison shown here. We retain the original 121 source records and identify this additional witness separately.

\section{Where two earlier techniques meet}\label{s:host}
The arithmetic argument must put a geometric construction and a cohomological estimate on a common host. To read \opref{G17}, let \(\mathcal H\) be the family of auxiliary hosts chosen after fixing the target character \(\psi\) and an allowed loss \(\varepsilon\). At scale \(x\), write \(I_{\mathcal H}(x)\) for its allowed hosts. Let \(C(x,i)\) say that the geometric chain works on \(i\), and \(A(x,i)\) that the arithmetic estimate holds there. The fixed character set \(F\) in Section~\ref{s:window} determines the observable. The host family \(\mathcal H\) supplies auxiliary fields on which to estimate it. For sufficiently small \(\varepsilon>0\), the family and the constants are chosen before a lower cutoff \(b\) is specified. There are arbitrarily late \(Z\ge b\) with \([Z,Z^{3/2}]\) in its good set. Take \(Z\ge\max(b,x_1,x_G,x_E)\), where \(x_1\) is the threshold for the final bound and \(x_G,x_E\) those for the geometric and arithmetic inputs. Every \(x\) of the promised interval then qualifies. The logical move at each such \(x\) is
\begin{equation}
 \bigl(\exists i\in I_{\mathcal H}(x)\ C(x,i)\bigr)\ \land\
 \bigl(\forall i\in I_{\mathcal H}(x)\ A(x,i)\bigr)
 \ \Longrightarrow\
 \exists i\in I_{\mathcal H}(x)\,[C(x,i)\land A(x,i)] .\label{e:host}
\end{equation}
Choose the geometric witness \(i=i(x)\) and specialize the universal assertion to it. This gives the same host \(H\), field \(H.E\) and finite set \(H.TT\) in both estimates. A fixed index throughout the interval would be a stronger requirement. If the second hypothesis were merely existential, the inference could fail on the two-element set \(\{a,b\}\), with \(C\) true only at \(a\) and \(A\) only at \(b\). Enlarging the families independently does not remedy that failure. The historical obligation is to obtain both estimates with the same family, target, loss and admissible scales. Taylor and Wiles use the same auxiliary level \(Q_m\) for deformation and Hecke rings at precision \(p^m\). Its primes satisfy \(q\equiv1\bmod p^m\) with distinct residual Frobenius eigenvalues \cite[\S\S1, 4 and Appendix]{tw}. Harris and Kudla transfer a fixed triple of cuspidal representations with trivial product of central characters to a common quaternion algebra, subject to local compatibility \cite[(0.1), (5.17)]{hk}. Each uses compatible auxiliary data. Neither comparison in the \art{reconstruction-v2/G17-common-host.md}{common-host record} supplies both estimates in the required strength. The local logical implication is exact even though the full historical reconstruction of this operation is open.

A second example concerns multiplicity (\opref{G31}). In Stepanov's finite-field argument an auxiliary polynomial vanishes to high order. After zero-counting with multiplicity the estimates contain competing costs of orders \(p/m\) and \(m\). The choice \(m=\lfloor\sqrt{p/(3d)}\rfloor\) in his setting balances them \cite[\S3, (24)--(25)]{stepanov}. Thus the combination of multiplicity and a square-root choice already occurs in one earlier argument. Bost uses filtered evaluation maps and their heights to control arithmetic costs associated with successive jets \cite[Props.~4.5--4.6]{bostmethod}. This gives another earlier component for the geometric comparison. Alp\"oge's account explicitly credits Claude with suggesting a theta chain of length about \(\sqrt X\) for a von Mangoldt sum of length \(X\) \cite[p.~1]{remark}. In the release, \(\delta_1=x^{-\varepsilon/8}\) and the chosen even chain length is \(m=2\lceil\sqrt{x\delta_1}/2\rceil\). The density bound \(|T|/n\ge\delta_1/2\) makes \(x/m\) and \(m/\delta_1\) the competing scales. Their equality gives the design scale, and integer rounding changes it by less than two. The gain is conditional on a signed height lower bound, a reproducing identity at the fixed theta test and divisibility of normalized jets. Transferring the balance requires a uniform estimate for repeated lifts on the same admissible chain, including its period and integral data. The \art{reconstruction-v2/G31-writeup.md}{multiplicity comparison} records where the dictionary stops. Historical resemblance, local implication and documented author credit answer different questions.

\section{From declarations to passages worth reading}\label{s:graph}
The preceding comparisons turn on the sign of an excursion, a digit bound and agreement on an auxiliary family. To locate the corresponding passages in millions of lines of Lean, we used the pattern of references among declarations. The role of the graph is to narrow down where a reader should inspect both ends of an inference. We first recover possible routes to the five conclusions, then compare several ways of choosing neighborhoods along those routes.
\subsection{Fix an edition and trace the targets}
Let \(D=(V,E)\) be the released projection of the source-owned Lean declarations. An edge \(u\to v\) records a reference to \(u\) in the elaborated type or body of \(v\). We retain one ordered pair with a mask recording the kinds of reference. Compiler-generated helpers are folded according to the graph publisher's convention. Core Lean and Mathlib lie outside this projection \cite{graph,atlas}. For the five target declarations \(T\), define their backward cone by
\[
 C(T)=\{u\in V:\text{there is a directed path from }u\text{ to some }t\in T\}.
\]
Here a path of length zero is allowed. Traversing reversed adjacency from each root gives a five-bit membership mask for every reachable declaration. This procedure identifies recorded dependencies. A reference can enter the compiled expression through an implicit argument. An alternative proof of the same statement may use different dependencies.

\begin{table}[htbp]\centering\small
\caption{Three populations used in the study. Only the first two are nested as displayed. The third takes a different projection of the full release.}\label{t:population}
\begin{tabular}{@{}lrr@{}}\toprule
Population & Declarations & Distinct ordered pairs\\\midrule
All source-owned declarations, type or body & 1,063,440 & 10,944,946\\
Backward cone of the five roots, type or body & 807,003 & 8,197,645\\
All theorems and lemmas, body pairs between them & 818,755 & 1,699,281\\\bottomrule
\end{tabular}
\end{table}

Of the 807,003 reachable declarations, 806,978 reach \emph{every} target. Following only body references in the full source-owned graph reaches 801,901 declarations. In the separate theorem/lemma population of Table~\ref{t:population}, 648,297 declarations belong to the original five-target cone. A link through a definition disappears when the statistical projection retains only direct pairs of theorem or lemma endpoints. These choices explain why the statistical and reachability denominators differ.

\subsection{Which theorems should be read together?}\label{s:represent}
A theorem can resemble another in two quite different ways. They may invoke the same lemmas, or different lemmas may play similar roles for their users. Keep the two questions separate. In the theorem-and-lemma graph of Table~\ref{t:population}, let \(P(v)\) be the set of prerequisites of \(v\) and \(U(v)\) the set of declarations whose proof bodies use \(v\). Comparing exact nonempty sets \(P(v)\) detects repeated collections of premises. Comparing their overlap also finds partial matches. The archive admits two different premise sets \(X,Y\) when they share at least two members and their Jaccard similarity \(|X\cap Y|/|X\cup Y|\) is at least \(0.70\). It makes the same comparison for user sets. A repeated pair of premises can also define an overlapping family, so a lemma used in two different arguments may belong to both. Appendix~\ref{a:features} gives the weighting and sensitivity rules.

To find the second kind of resemblance, replace the names of neighbors by the \emph{distribution} of their source sections, retaining a few frequent names as landmarks. Write \(z_P(v)\) and \(z_U(v)\) for the resulting 41-coordinate descriptions of the premises and the users. A zero vector records an absent direction. This gives four ways of grouping declarations (Table~\ref{t:views}). Each partition assigns a single group label to an eligible declaration. Its subscript names the grouping rule. Only declarations with a premise can enter the premises-only fit. Removing user information changes the eligible population and can also change the selected resolution.

\begin{table}[htbp]\centering\small
\caption{Four partitions of the theorem-and-lemma graph. The assigned population and the fitted resolution are part of each specification.}\label{t:views}
\begin{tabular}{@{}llrr@{}}\toprule
Partition & Input and grouping rule & Groups & Assigned\\\midrule
Context \(\pi_C\) & Premises and users, \(k\)-means &16&798,081\\
Premises \(\pi_P\) & Premises alone, \(k\)-means &12&526,219\\
Rank-augmented \(\pi_R\) & Context and three reuse ranks, \(k\)-means &16&798,081\\
Ward \(\pi_W\) & Context, minimum-variance merging &16&798,081\\\bottomrule
\end{tabular}
\end{table}

In the context fit, squared Euclidean distance adds the discrepancies between the two premise profiles and between the two user profiles. In the rank-augmented fit the three additional discrepancies measure direct reuse, short chains of reuse, and recursive importance. We write \(\pi_R\) for this partition by context and reuse. Its archive column is \texttt{heat\_cluster}. Here the reuse coordinates rank bounded-length walks and recursive reuse on the graph. No heat-equation evolution is fitted. Ward grouping asks how much changes when the \emph{same} context coordinates are grouped by successive merges \cite[pp.~237--238]{wardmethod}. It starts from 96 preliminary groups and is cut at the context fit's resolution. The three other fits use careful seeding followed by repeated nearest-center assignment and averaging \cite[\S\S2.1--2.2]{seedmethod}. Of all 818,755 theorems and lemmas, 271,862 have users but no premises in the restricted graph. They can enter the context fit but cannot enter the premises-only fit. A further 20,674 have neither type of neighbor.

\begin{figure}[H]\centering
\includegraphics[width=.91\linewidth]{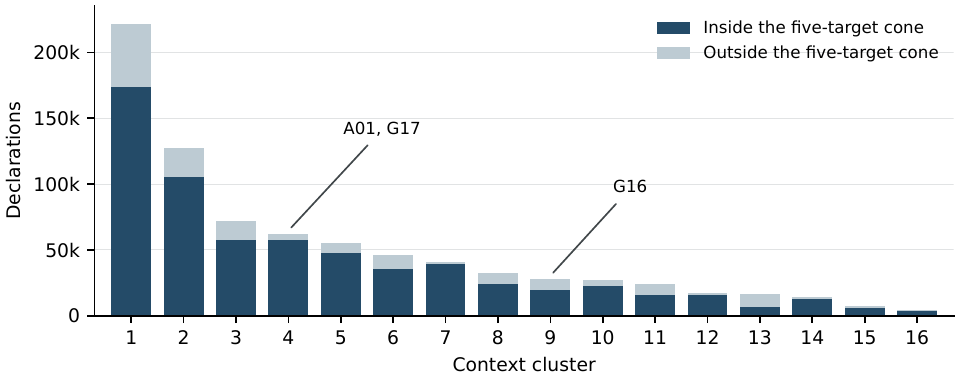}
\caption{Membership of the 16 context clusters. Each full bar counts assigned theorems and lemmas across the release. Its dark portion lies in the five-target cone. Dark segments sum to 644,505 declarations inside the cone and pale segments to 153,576 outside. The two annotated groups contain the example pairs read in Sections~\ref{s:window}, \ref{s:sphere} and~\ref{s:host}. The repeated-lift example G31 has no eligible endpoints and therefore has no bar label. Cluster numbers are local to this fit.}\label{f:clusters}
\end{figure}

Why use 16 context groups? Adding centers reduces the fitting error. On the tuning sample the rule selects the interior point furthest below the chord joining the normalized errors at two and 48 groups, giving 16. A different question, separation from the nearest alternative cluster as measured by silhouette \cite{silmethod}, favors 48 on the same tuning sample. Figure~\ref{f:clusters} uses the first choice to provide a reading scale. Appendix~\ref{a:features} gives the criteria, eligibility rules and parameter choices in a form that can be reimplemented.

\subsection{Check what the clusters preserve}
Agreement depends on which similarity one intended to measure. Compare partitions only on declarations assigned by both, using the adjusted Rand index of Hubert and Arabie \cite{rand}. It measures how often two rules keep the same pairs together, relative to chance under fixed group sizes. Table~\ref{t:ari} reports all six pairwise comparisons. Context and Ward give the highest agreement, \(0.841\), when the features are held fixed. The lowest agreement, \(0.520\), occurs when one partition sees only prerequisites and the other also sees downstream uses and global importance. The premises-only comparisons change three things together: the features, the eligible fitting population and the selected number of groups. Restricting the final comparison to jointly assigned declarations aligns the observations but cannot undo those fitting differences. All four rules use information about source sections. The high context--Ward agreement measures the effect of grouping the same feature vectors in two ways. Its interpretation depends on that shared input.

\begin{table}[H]\centering\small
\caption{Adjusted Rand agreement. Each cell uses the intersection of the two assigned populations. It contains 526,219 declarations for comparisons with premises alone and 798,081 otherwise.}\label{t:ari}
\begin{tabular}{@{}lrrr@{}}\toprule
 & Premises & Rank-augmented & Ward\\\midrule
Context &0.770&0.664&0.841\\
Premises & &0.520&0.787\\
Rank-augmented & & &0.621\\\bottomrule
\end{tabular}
\end{table}

We then made a separate, smaller check that connects those statistical descriptions to the actual passages used in the historical inventory. The 58 entries cite 56 distinct ordered example pairs. For each pair \((u,v)\) and each model \(m\), compare the labels \(c_m(u),c_m(v)\) only if both exist and are positive. Missing endpoints and zero labels both enter the unavailable category. Table~\ref{t:pairs} reports the result of this join. Each row counts the same 56 pairs once.
\begin{table}[H]\centering\small
\caption{Do the two ends of a cited example dependency fall in the same statistical cluster? These examples were selected for close reading.}\label{t:pairs}
\begin{tabular}{@{}lrrr@{}}\toprule
Representation & Same & Different & Unavailable\\\midrule
Context, both directions &36&7&13\\
Ward, same features &27&16&13\\
Premises only &30&8&18\\
Rank-augmented context &38&5&13\\\bottomrule
\end{tabular}
\end{table}
The dependencies cited for the power window (\opref{A01}) and the common host (\opref{G17}) each have both endpoints in context cluster 4. Their historical decisions differ. Figure~\ref{f:clusters} puts these labels in perspective. Of the 62,469 declarations in group 4, about \(96.0\%\) have the same leading source section, automorphic arithmetic. In group 9, which has 28,181 members, even the largest source section accounts for only \(4.9\%\). The additive construction (\opref{G16}) has both endpoints in cluster 9. Neither endpoint of the example for the repeated lift (\opref{G31}) occurs in the strict membership table. A reader following only the primary partition would miss the last example and would receive no hint of the logical difference between the first two. For \opref{A01}, the producer and consumer have two premises apiece and respectively one and two theorem users. All those neighbors are in the same source section and none is a selected landmark. Their 82 context coordinates therefore agree exactly, although their numbers of users differ. Their full-graph reuse scores are 33.642 and 50.299. Adding the three ranked coordinates gives squared distance \(0.3943\), and both declarations still enter group 4 of that fit. For \opref{G31}, both ends are outside the theorem/lemma population. Context can suggest what to read beside an already located passage. The audit did not measure its ability to retrieve the inventory. The historical judgment comes from reading their mathematics. The example pairs were selected retrospectively, so the table gives no estimate of the chance that a random dependency crosses a cluster.

\subsection{Direct links and routes to the target}
One can also group declarations by \emph{actual links}, ignoring their section profiles. The archive optimizes modularity on the symmetrized body graph by local moves and aggregation \cite{communitymethod}, then splits disconnected groups. At resolution one the resulting 4,197 connected communities retain \(1{,}619{,}542\) of the \(1{,}699{,}281\) pairs internally. Agreement with the context partition is only \(0.058\) on the same 798,081 active declarations. Community resolution, different group sizes and a different objective all matter here. Alternatively, the \art{analysis/clustering/hierarchy/README.md}{target-rooted hierarchies} group declarations along paths to the five conclusions and preserve a witness for each next step. A reader seeking a passage that bridges fields can therefore start with a link crossing a graph community, check whether its endpoints still have similar use profiles, and follow their paths to the conclusion. The source declarations then decide what that particular link contributes. The \art{analysis/clustering/REPRODUCE.md}{cross-method comparison} joins the answers by stable declaration ID.

\section{Coverage, comparison and interpretation}\label{s:coverage}
\subsection{Can the catalogue stand in for the whole proof?}
There is a direct test of that inference. Remove the 56 distinct cited example pairs and rerun backward reachability from the five targets. There are still 464,354 reachable declarations. The examples are genuine dependencies, yet they are not a cut that separates all five targets from their upstream mathematics. In the broader audit, 3,475 declarations are linked to an operation, junction or checked forwarding record. The other 803,528 of 807,003 have no such link. Of 8,197,645 pairs, 2,345 have an explicit tag, including 2,292 with a pilot or forwarding disposition. This leaves 8,195,353 without that level of review. Some of the unassigned declarations may be formal plumbing and many can implement the same mathematical move. Treating them all as additional ideas would be as unwarranted as treating them all as understood.

A second test starts from the source rather than a known operation. A backward reading identified a missing move, coordinatewise localization of a finite free lattice (\op{R01}). Subsequent probes include an Iwahori double-coset calculation (\op{B01}). The versioned atlas therefore preserves the original 58 as the denominator of the historical census and labels later additions separately. The larger original-release register of 66 has 60 local derivations, five open entries and one scope correction. Its 34 named junctions have 28 local derivations and six open entries. Three further original-release pilot entries and nine rewrite comparisons bring the published operation table to 78 rows. Seven of the nine rewrite comparisons have a local derivation. Each register retains its edition and counting unit. The arithmetic obstacle already occurs on a fixed level--prime example: four rank-three adjoints meet the tested residual condition on 2,940 of 3,780 abelian classes, or \(7/9\). A separate construction covers a further positive-density refinement. The required producer quantifies over every separating mark and then over varying admissible fields. The density calculation gives a concrete partial result at that interface \art{reconstruction-v3-4-followup/outcome.md}{(fixed-datum calculation and exclusions)}.

Finally, trace the five exports back through Figure~\ref{f:route}. Each has a reconstruction conditional on the common arithmetic estimate. The audited historical chains do not independently supply that estimate at its full strength. Consequently none of the five has an \emph{unconditional end-to-end historical derivation} in this atlas. That is a statement about the historical dossier. The independently checked Lean terms answer the formal validity question \cite{sutherland}. The most informative boundary in this study is that one can explain many operations precisely, and even derive them locally, while the compatibility of their inputs still carries mathematical content.

\paragraph{When would local derivations suffice?}
A precise sufficient condition helps assess the coverage question. Choose a finite directed acyclic graph of \emph{obligations} for one target. At each vertex record a proposition with its parameters. Give each leaf either a dated theorem with a checked specialization or an explicitly admitted background axiom. At every other vertex give a derivation of its proposition from its predecessors, including the substitutions needed to identify parameters at every incoming edge. If these records cover all premises of the chosen derivations, the leaf propositions imply the target. Indeed, topological induction gives the proposition at each successive vertex, hence at the root representing the target. If a free premise is still present, the induction yields only a conditional statement. This elementary criterion explains why a collection of correct local derivations does not certify its own completeness. It also permits batching repeated instances: supply a common derivation and check the substitution and side conditions for \emph{every} member of the batch. A single attractive exemplar cannot discharge the remaining instances.

\subsection{What the evidence says about AI-assisted discovery}\label{s:attribution}
The same historical count can arise in different ways. A mathematician may suggest an analogy, a model may propose a change of scale, or readers may recognize a much older argument after the proof appears. In the tower construction Alp\"oge explicitly names Behrend \cite[item~19]{remark}. For the theta-lift chain, he describes Stepanov's multiplicity argument as an ancestor and reports that Claude suggested a chain of length \(\sqrt X\) for a von Mangoldt sum of length \(X\) \cite[p.~1]{remark}. For the common-host comparison in Section~\ref{s:host}, the evidence is a mathematical correspondence identified in the audit. Here the formal text shows what mathematics was used. Of these records, only the author's account speaks directly to a suggestion made during the collaboration.

The comparisons document earlier mathematics in the finished product of this collaboration. The two attribution records above also show how a narrower claim about a particular suggestion can be supported. The observed quantity is the fraction of catalogued operations with a demonstrable antecedent. Estimating how often an AI system retrieves a particular argument, or how its behavior compares with an unaided mathematician's, would require independent evidence about discovery and a comparison population.

A concrete model task is to return an earlier statement, the substitution that specializes it, and the hypotheses that still need checking at the intended use. In the common-host example (Section~\ref{s:host}), this means checking whether the same field, character family and scale serve both branches. A controlled test could compare the same model on the same tasks with and without these checks under a fixed compute budget. Outcomes could include the proportion of proposed steps independently checked as applicable and the number of assumptions or witness choices a mathematician needs to repair.

\subsection{What does this add to the other accounts?}
Alama, Mamane and Urban \cite{alama} developed extraction and applications of proof dependencies for Coq and Mizar. That work motivates specifying which references are counted here. The public source graph \cite{graph} makes a backward traversal feasible. The release, the author's note and Sutherland's checks \cite{release,remark,sutherland} supply the object of study and much of the context a reader needs before asking historical questions.

Several subsequent accounts also confront the size of this particular proof. Rubinstein's zeta exposition isolates thirteen hypotheses for its main inequality and distinguishes portions for which it gives arguments \cite{rubinstein}. Naskr\k{e}cki's map separates arithmetic supply, estimates, the analytic engine and endpoints \cite{naskrecki}. Wang also asks which inferences follow from prior human mathematics and checks agreement of the objects where branches meet. He switched on 26 November to Sernau's weighted classical-zeta rewrite and reports an independent derivation for that route \cite[p.~1]{wang}. Here we fix the original five-export edition and publish a census with negative comparisons and the exact hypothesis at which its historical reconstruction stops. Sernau's implementation \cite{sernau} provides a different comparison: its shorter formalization lets us ask whether a change of architecture preserves a particular operation. The favorable auxiliary point in its window comparison \op{C01} and the bound at \emph{every} primary point in the original \opref{A01} have different quantifiers. They cannot silently share a historical verdict. In the compact source, after a primary scale \(x\) and coefficient are fixed, one chooses \(u\in[t,t^2]\) with \(t=10^6\log x\), then uses \(u\) to update the auxiliary data. The original estimate has to hold at every primary point of a single window. The \art{backwards-audit/sernau.md}{consumer-by-consumer comparison} records the different observables and quantifiers. The pre-release cutoff for the historical census stays fixed.

The intended reader can work in both directions, from an earlier text to a particular consumer, or from a consumer to the first unmatched hypothesis. This is a design for human interpretation. Weber and Mej\'ia-Ramos found in interviews that research mathematicians read proofs to extract methods as well as to check arguments \cite{webermethod}. Kambhamettu et al.\ link proof text to formal declarations and worked examples in an interactive reading environment \cite{explorablemethod}. Here a reader can follow a further link from the declaration to an earlier argument and inspect the first hypothesis that fails to transfer. Experiments by Hodds, Alcock and Inglis \cite{hodds} found benefits of self-explanation training for student proof comprehension. They do not measure the benefit of the present atlas to researchers. A reader study could ask participants to identify the invalid inference in~\eqref{e:host} under existential arithmetic supply, or to say which sign in Lemma~\ref{l:sign} matters, before and after consulting a reading route. Such a study would test human understanding independently of historical coding.

\section{Applying the method to another large formal proof}\label{s:transfer}
The part that transfers is the correspondence between three things a reader can inspect: a reference in the formal text, the mathematical inference made at that reference, and a passage in an earlier work. A formal identifier anchors the first. A statement of what the later argument needs anchors the second. A dated passage and an explicit correspondence between mathematical objects anchor the third. The three records can be corrected independently. In particular a change of clustering algorithm should change the list of passages proposed for reading without silently changing a historical judgment already made about a passage.

\paragraph{Choose the population and the routes.}
For a new proof, fix its public edition, the target statements and the boundary of the imported library. Give an edge a meaning that can be implemented in that proof assistant. Store both declaration IDs and human-readable source locations. Count how many declarations reach the target before filtering by declaration type. Compare lists of premises, profiles of mathematical use, and routes back to the target. Keep a list of declarations outside the statistical projection. In this study that last step matters for the repeated-lift example. A future study could specify before reading how it will select within-group pairs, cross-group pairs, unassigned declarations and random source passages, and record inclusion probabilities if it aims to estimate frequencies in a larger population.

\paragraph{Read a reference as an inference.}
Write the earlier-in-the-proof hypotheses \(H(\lambda)\), the proposed conclusion \(B(\lambda)\), and the place that uses it. The parameter tuple \(\lambda\) includes any character, auxiliary host, scale, normalization or choice on which the inference depends. Record which parameters are fixed, which are chosen and in what order. If a passage does two jobs for different consumers, record the two jobs separately. Repeated wrappers can share an entry when substitution and side conditions have been checked for each instance. A failed substitution becomes its own obligation. For~\eqref{e:window} this procedure singles out a bound at every point of one interval. A bound at a single favorable point would go in another entry.

\paragraph{Compare sources and compose the local arguments.}
Search names of the transformation, its mathematical purpose and the objects it acts on, including synonymous operations in neighboring fields. For a prospective replication, retain the query, date, collection searched, passage examined and reason for each acceptance or rejection. The present atlas stores the resulting candidates and judgments. Its retrospective records do not permit a measurement of search recall. For each candidate write the prior assumptions, the passage locator, the correspondence with \(H,B,\lambda\), and any remaining hypothesis. Deduplicate editions of the same example. A useful negative comparison records exactly which sign, quantifier or object breaks the identification. A search that returns no qualifying instance ends with its scope and the sources checked. It gives a reproducible search outcome while leaving priority open. Keep the count of comparable prior uses separate from the judgment about whether the local conclusion follows at the required inputs. Trace any end-to-end reconstruction backward through its remaining assumptions. The common-host counterexample in Section~\ref{s:host} is a minimal test of this last step.

\paragraph{Publish enough for a second reader to disagree precisely.}
Release the formal anchors, alternative groupings, mathematical records, accepted and rejected sources, and the aggregation code. Report coverage of declarations separately from coverage of the selected operations. A replication record should include the release and target, producer and consumer spans, fixed parameters, input and output formulas, dated prior passage, substitution, residual hypothesis and verdict. Store search history alongside unsuccessful candidates. Close a local record only when every residual hypothesis is either discharged or explicitly assumed at that interface. Close an entire route only when those assumptions have been supplied through its predecessors. Provide a short reader's route in which every arrow names the fact passed to its successor, as in Figure~\ref{f:route}. To test the reader's route on a different theorem, ask a reader to reconstruct one inference and explain a nearby case in which it fails. To test the historical claims, give another reviewer the source passages and hypotheses to code independently. These are different outcomes. The present retrospective study has no blinded independent human ratings of all 58 entries and no controlled reader study or matched human-only proof cohort. The archived pilot contains a second model-based reading. The reusable contribution is the procedure and its evidence trail. Its performance on another proof remains an empirical question.

\section{Conclusion}
We located a substantive earlier technique for each of the 58 selected operations of the Alp\"oge--Claude proof. The case for recombination is strongest where one can exhibit the same move doing the same work in an earlier proof, as happens in 48 entries. In seven further cases one can write out how earlier ingredients yield the local conclusion at its stated inputs. Recognizing a sphere is only the beginning of such a comparison: the proof has to preserve its progression-free property while retaining enough points for the arithmetic application. The common-host example shows why such coordination can carry mathematical content: the two arguments must work for the same auxiliary object.

The common host gives this limit a precise form. An arithmetic bound proved on some admissible field and a chain constructed on some admissible field can fail to meet. Explaining the full route requires both estimates at the field actually chosen for each scale. For a reader, the practical gain is the ability to pass from an unfamiliar Lean declaration to an earlier argument, then return to the exact hypothesis needed here. For the study of AI-assisted discovery, these correspondences provide a testable account of reuse in one proof. A future comparison can apply the same criteria to human-only and AI-assisted arguments, with independent readers evaluating the proposed precedents.

The historical comparison gives a concrete direction for improving AI-assisted proofs. A useful model proposal would identify an earlier argument, specialize its hypotheses, and check that they hold together. Mathematicians can work on the junctions the atlas exposes by finding a common witness, sharpening an estimate, or simplifying the assembly. For this proof, deriving the shared weighted prime-power estimate from earlier work remains the test for an end-to-end historical reconstruction. The effect of these proposed checks on model performance is a question for a controlled comparison.

\paragraph{Data, code and assistance.}
The \atlaslink{cited edition of the GitHub repository} preserves the inventory, the dated source comparisons, the graph and clustering data, and the argument records used in this paper \cite{atlas}. The \art{REPRODUCING.md}{reproduction instructions} identify the full inputs. The source bundle includes an offline atlas and scripts that reproduce Tables~\ref{t:pairs} and~\ref{t:census}. Subsequent extensions and corrections can be found in the \href{https://github.com/leoask2002/Riemann-Hypothesis-a-Human-Centric-Proof-Analysis}{development repository}. OpenAI systems assisted with code, source comparisons, analysis and manuscript preparation. The underlying proof credits the collaboration described by Alp\"oge \cite{remark}.

\appendix
\section{Definition and comparison of the four partitions}\label{a:features}
This appendix specifies the procedure used for Table~\ref{t:views}. The \art{analysis/clustering/statistical/cluster.py}{fitting code}, \art{analysis/score_graph.py}{graph scores} and \art{analysis/clustering/statistical/output/model-selection.csv}{resolution scan} fix the numerical conventions.

\paragraph{Overlapping families.}
For \(D\in\{P,U\}\), \(D(v)\) is a set of distinct neighbors. For each neighbor \(f\), let \(n_f=|\{v:f\in D(v)\}|\) among all \(n=818{,}755\) theorem heads. The frequency-weighted overlap replaces cardinality in the Jaccard ratio by the sum of \(w_f=1+\log((1+n)/(1+n_f))\) over the corresponding intersection or union. This is an inverse-frequency weighting in the sense of Sp\"arck Jones \cite{idfmethod}. The archive offers the weighted and unweighted \(0.70\) thresholds and a stricter \(0.85\) check, with at least two common neighbors for comparisons of different sets. Identical nonempty sets are recorded separately, including equal singletons. A recurrent two-premise family contains the heads whose premise sets contain \(\{a,b\}\), for \(a\ne b\), when at least three heads and two different full premise sets are represented. A family has a concrete witness in its two anchor lemmas.

\paragraph{Directional features.}
Rank the source sections by the number of endpoint occurrences in the theorem body-edge table, counting both ends. Keep the leading 24, put the rest in a 25th section, and denote the resulting section of \(u\) by \(s(u)\). For each direction \(D\), the set \(A_D\) consists of the 16 IDs occurring in the most sets \(D(v)\). Thus premise landmarks rank by numbers of users, and user landmarks by numbers of premises. Section names and declaration IDs in increasing order resolve ties in the respective selections. For \(D(v)\ne\varnothing\), define
\begin{align}
 p^D_j(v)&=\frac{|\{u\in D(v):s(u)=j\}|}{|D(v)|},\qquad 1\le j\le25,\\
 z_D(v)&=\left( (\sqrt{p^D_j(v)})_{j=1}^{25},\
                 (\tfrac12\mathbf1_{\{a\in D(v)\}})_{a\in A_D}\right)\in\mathbb R^{41}.
 \label{e:features}
\end{align}
Set \(z_D(v)=0\) if \(D(v)\) is empty. For two nonempty neighborhoods with section distributions \(p,q\), their contribution to squared distance is
\[
 \|\sqrt p-\sqrt q\|_2^2+\tfrac14\big|(D(v)\mathbin{\triangle}D(w))\cap A_D\big|.
\]
For example, if the section distributions agree and the neighborhoods differ on just two named landmarks, the squared distance in that direction is \(1/2\). If they differ only on unnamed neighbors within one section and the section proportions stay fixed, the distance is zero. The first summand is twice the squared Hellinger distance with convention \(H^2(p,q)=1-\sum_j\sqrt{p_jq_j}\) \cite[eqs.~(12)--(13), p.~275]{hellmethod}. The second measures disagreements on the named landmarks. A disagreement on one landmark therefore contributes exactly \(1/4\). These choices suppress distinctions among unlisted neighbors that have the same section profile. They are implementation parameters that another project can vary. The reported partition comparisons do not isolate the effects of the section cutoff or the landmark weight.

\paragraph{Reuse ranks.}
Let \(N=|V|\) in the full source-owned graph, with one arc per ordered pair. Write \(M_{uv}=\mathbf 1_{\{u\to v\}}\) and \(w_j=M^j\mathbf1\). Thus \(w_j(v)\) counts walks of length \(j\) starting at \(v\), and \(w_1\) is its number of direct users. Two walks may reach the same declaration. For a finite set \(S\) with more than one element define \(r_S(f,v)=|\{u\in S:f(u)<f(v)\}|/(|S|-1)\). The archive's short-range score on the full graph is
\[
 h(v)=10^{-3}\left\lfloor \frac{10^5}{3}\sum_{j=1}^3 r_V(w_j,v)\right\rfloor .
\]
For recursive reuse, the random walk goes in the reverse direction, from a consumer to a uniformly chosen prerequisite. Let \(K\) be this row-stochastic transition matrix, replacing empty rows by the uniform distribution. With column-vector convention, the rank \(q\) satisfies \(q=0.15\,\mathbf1/N+0.85 K^{\mathsf T}q\) \cite[\S2.1.1]{pagerankmethod}. The implementation iterates to an \(\ell^1\) difference below \(10^{-10}\). It stores a positive rescaling of \(q\), which preserves ranks.

Let \(S\) now denote all theorem/lemma heads in the release, including the isolated ones. Define the three vectors used in the centroid fits by
\[
 x_C(v)=(z_P(v),z_U(v)),\qquad x_P(v)=z_P(v),\qquad
 x_R(v)=\bigl(x_C(v),r_S(w_1,v),r_S(h,v),r_S(q,v)\bigr).
\]
Their dimensions are \(82,41,85\). Thus the scores are constructed on the full graph and ranked again within \(S\). Strict inequality assigns tied scores the same coordinate. Because \(w_1\) also enters \(h\), the augmented view deliberately gives correlated aspects of reuse extra weight. \par\smallskip\noindent\textit{Example.} The following four-node graph distinguishes walks from mathematical operations. Take arrows \(p\to a,p\to b,a\to t,b\to t\). In the order \(p,a,b,t\), the counts of one-step walks are \((2,1,1,0)\), of two-step walks \((2,0,0,0)\), and of three-step walks all zero. Both walks of length two from \(p\) end at \(t\). The formula gives \(h(p)=66.666\) and \(h(a)=h(b)=11.111\). For recursive reuse the direction reverses: \(t\) sends half its transition mass to each of \(a,b\). This is a calculation on four invented vertices. Figure~\ref{f:clusters} reports measurements from the released graph.

\paragraph{Fitting and choosing a resolution.}
For feature vectors \(x_v\) on the eligible set \(I\), the loss for \(k\) centers is
\[
 L_I(\mu_1,\dots,\mu_k)=|I|^{-1}\sum_{v\in I}\min_{1\le j\le k}\|x_v-\mu_j\|_2^2 .
\]
For each \(k\in\{2,4,8,12,16,24,32,48\}\), the implementation tries three \(k\)-means++ initializations on 18,000 declarations \cite{seedmethod}. A disjoint sample of 1,536 chooses the best start by its mean squared distance \(e_k\). The interior \(k\) maximizing
\[
 g_k=\frac{e_2-e_k}{e_2-e_{48}}-\frac{k-2}{48-2}
\]
sets the resolution. For context, \(g_{12}=0.427,\ g_{16}=0.456,\ g_{24}=0.376\). For context, the tuning losses \(e_k\) at \(k=2,16,48\) are respectively \(0.975,0.338,0.137\). The selected centers are refit on the full eligible population for up to 35 iterations. The rank-augmented fit reached that cap while its objective was still decreasing. For Ward, assign eligible context vectors to 96 preliminary centers learned on the fitting sample, then recompute the groups' means and masses on all eligible declarations. Merge the pair minimizing
\[
 \Delta(A,B)=\frac{|A||B|}{|A|+|B|}\|\bar x_A-\bar x_B\|_2^2
\]
until 16 groups remain. This is the increase in total within-group sum of squares, conditional on keeping the 96 preliminary groups intact \cite{wardmethod}.

\paragraph{What the two diagnostics compare.}
For an assigned point let \(a\) be its mean distance to other points in its group and \(b\) its smallest mean distance to another group. Its silhouette is \((b-a)/\max(a,b)\), with zero for a singleton or a zero denominator \cite[\S2, pp.~55--56]{silmethod}. On the context tuning sample its mean is \(0.585\) at 16 groups and \(0.734\) at 48. A separate 2,048-declaration diagnostic excludes observations used for initial fitting and tuning. It gives \(0.605\) for context and \(0.600\) for Ward after the full-data fits. Those final fits include the diagnostic observations, so this measures separation in the fitted data.

For agreement between two partitions, form their contingency table \((n_{ij})\) on the common assigned population of size \(m\), with row and column totals \(a_i,b_j\). Put \(T=\sum_{ij}\binom{n_{ij}}2\), \(A=\sum_i\binom{a_i}2\), \(B=\sum_j\binom{b_j}2\), and \(Q=\binom m2\). In the nondegenerate comparisons reported here the adjusted Rand index is \cite[\S2.1, (2)--(5)]{rand}
\[
 \operatorname{ARI}=\frac{T-AB/Q}{(A+B)/2-AB/Q}.
\]
This statistic is invariant under permutations of group labels. It asks whether two clustering rules keep the same pairs together. Table~\ref{t:pairs} asks a different question about a fixed set of 56 cited dependencies and one partition at a time. Neither statistic uses a historical judgment as a fitting label.

\section{Inventory of the 58 operations}\label{s:inventory}
The identifiers retain the numbering of the frozen inventory. \(H\) counts distinct qualifying historical uses of the \emph{whole} operation, with \(2+\) denoting two or more. Every row with \(H=0\) has earlier component evidence. \(D\) records local derivation at the stated inputs, \(O\) an open implication, and \(S\) a corrected scope. Each identifier links to its decision row in the cited GitHub edition, the operation name to its Lean producer, and each author label to a candidate historical comparison. The links include accepted, partial and rejected comparisons; alphabetic or printed order carries no verdict. The worked decisions in Sections~\ref{s:window}--\ref{s:host} and \texttt{anc/worked-evidence.csv} give source-level roles for the examples examined here. The interactive inventory is also included as \texttt{anc/atlas.html} in the source bundle. An entry can be partial or rejected. The recorded locators range from numbered theorems to topic descriptions. Their dates and mathematical roles are supplied with the source package and in the \art{data/historical-evidence.csv}{public evidence table}. In particular a second link is never sufficient reason to raise \(H\).
{\small
\setlength{\tabcolsep}{4pt}
\begin{longtable}{@{}l>{\raggedright\arraybackslash}p{.74\linewidth}cc@{}}
\toprule ID & Operation and historical comparisons & $H$ & Local\\\midrule\endfirsthead
\toprule ID & Operation and historical comparisons (continued) & $H$ & Local\\\midrule\endhead
\bottomrule\endfoot
\hypertarget{operation-A01}{\art{data/operations.csv?plain=1\#L2}{A01}} & \href{https://github.com/leanprover-community/riemann-hypothesis/blob/40e56bab026552e089d7afcfeff08d2defb9c005/src/Development/AutomorphicArithmetic/DedekindLFunctions/LandauTheorems/ZeroFreeOfRpowWindow.lean\#L11}{Whole good windows at arbitrarily late scales}\newline{\footnotesize \href{https://personal.math.ubc.ca/~gerg/teaching/592-Fall2018/papers/1986.Kaczorowski_1.pdf}{Kaczorowski \& Pintz 1986} \(\cdot\) \href{https://arxiv.org/abs/1912.00853}{Schlage-Puchta 2019}} & 1 & D\\[2pt]
\hypertarget{operation-A02}{\art{data/operations.csv?plain=1\#L3}{A02}} & \href{https://github.com/leanprover-community/riemann-hypothesis/blob/40e56bab026552e089d7afcfeff08d2defb9c005/src/Formalism/SharpRestriction/RamificationFrobenius/TotientGaloisClasses/TopWin.lean\#L68}{Choose the loss after seeing the alleged zero}\newline{\footnotesize \href{https://personal.math.ubc.ca/~gerg/teaching/592-Fall2018/papers/1986.Kaczorowski_1.pdf}{Kaczorowski \& Pintz 1986} \(\cdot\) \href{https://websites.umich.edu/~lagarias/doc/bombieri.pdf}{Bombieri \& Lagarias 1999}} & 2+ & D\\[2pt]
\hypertarget{operation-A03}{\art{data/operations.csv?plain=1\#L4}{A03}} & \href{https://github.com/leanprover-community/riemann-hypothesis/blob/40e56bab026552e089d7afcfeff08d2defb9c005/src/Development/AutomorphicArithmetic/DedekindLFunctions/LandauTheorems/mellinGchiOfNeOne.lean\#L65}{Smooth a prime-power cutoff and transform the ramp}\newline{\footnotesize \href{https://arxiv.org/abs/1806.04930}{Languasco \& Zaccagnini 2018} \(\cdot\) \href{https://websites.umich.edu/~lagarias/doc/bombieri.pdf}{Bombieri \& Lagarias 1999}} & 2+ & D\\[2pt]
\hypertarget{operation-A04}{\art{data/operations.csv?plain=1\#L5}{A04}} & \href{https://github.com/leanprover-community/riemann-hypothesis/blob/40e56bab026552e089d7afcfeff08d2defb9c005/src/Development/AutomorphicArithmetic/DedekindLFunctions/LandauTheorems/mellinGchiModOne.lean\#L115}{Center the sum to cancel the unwanted pole at one}\newline{\footnotesize \href{https://arxiv.org/abs/1512.03144}{Mahatab \& Mukhopadhyay 2015} \(\cdot\) \href{https://www.cambridge.org/core/services/aop-cambridge-core/content/view/4850E213441EB81915C2D2C5587C74D4/S0008414X00018733a.pdf/on-a-conjecture-of-birch-and-swinnerton-dyer.pdf}{Kuo \& Murty 2005}} & 2+ & D\\[2pt]
\hypertarget{operation-A05}{\art{data/operations.csv?plain=1\#L6}{A05}} & \href{https://github.com/leanprover-community/riemann-hypothesis/blob/40e56bab026552e089d7afcfeff08d2defb9c005/src/Development/AutomorphicArithmetic/DedekindLFunctions/LandauTheorems/LogDerivLocal.lean\#L9}{Read a zero and its multiplicity as a simple pole}\newline{\footnotesize \href{https://msp.org/ant/2017/11-5/ant-v11-n5-p04-s.pdf}{Thorner \& Zaman 2017} \(\cdot\) \href{https://web.williams.edu/Mathematics/sjmiller/public_html/1/addcomments/RiemannPaper_1859_EZeta.pdf}{Riemann 1859}} & 2+ & D\\[2pt]
\hypertarget{operation-A06}{\art{data/operations.csv?plain=1\#L7}{A06}} & \href{https://github.com/leanprover-community/riemann-hypothesis/blob/40e56bab026552e089d7afcfeff08d2defb9c005/src/Development/AutomorphicArithmetic/DedekindLFunctions/LandauTheorems/poleData.lean\#L248}{Keep shared zeros visible in a positive character combination}\newline{\footnotesize \href{https://doi.org/10.1016/0022-314X\%2884\%2990089-1}{McCurley 1984} \(\cdot\) \href{https://www.cs.uleth.ca/~kadiri/articles/explicit_zerofree_regions_for_dirichlet_l_functions.pdf}{Kadiri 2018}} & 1 & D\\[2pt]
\hypertarget{operation-A07}{\art{data/operations.csv?plain=1\#L8}{A07}} & \href{https://github.com/leanprover-community/riemann-hypothesis/blob/40e56bab026552e089d7afcfeff08d2defb9c005/src/Formalism/SharpRestriction/RamificationFrobenius/TotientGaloisClasses/ExplicitFormulaErrorOfHostConditions.lean\#L105}{Keep one target inside a family and return to it}\newline{\footnotesize \href{https://arxiv.org/abs/0808.1408}{Dirichlet 1837} \(\cdot\) \href{https://msp.org/ant/2017/11-5/ant-v11-n5-p04-s.pdf}{Thorner \& Zaman 2017}} & 0 & D\\[2pt]
\hypertarget{operation-A08}{\art{data/operations.csv?plain=1\#L9}{A08}} & \href{https://github.com/leanprover-community/riemann-hypothesis/blob/40e56bab026552e089d7afcfeff08d2defb9c005/src/Development/AutomorphicArithmetic/DedekindLFunctions/LandauTheorems/WindowHypUOfWindowHyp.lean\#L29}{Move to log scale and differentiate a Laplace transform}\newline{\footnotesize \href{https://algo.inria.fr/flajolet/Publications/FlGoDu95.pdf}{Flajolet et al. 1995} \(\cdot\) \href{https://msp.org/ant/2017/11-5/ant-v11-n5-p04-s.pdf}{Thorner \& Zaman 2017}} & 2+ & D\\[2pt]
\hypertarget{operation-A09}{\art{data/operations.csv?plain=1\#L10}{A09}} & \href{https://github.com/leanprover-community/riemann-hypothesis/blob/40e56bab026552e089d7afcfeff08d2defb9c005/src/Development/AutomorphicArithmetic/DedekindLFunctions/LandauTheorems/landauWindow.lean\#L40}{Aim the peak of a high moment at the middle of the window}\newline{\footnotesize \href{https://www.fmi.uni-sofia.bg/sites/default/files/users/u847/gogpw.pdf}{Draganov \& Ivanov 2005} \(\cdot\) \href{https://www.wias-berlin.de/people/schoenma/BelomestnyMaiSchoenmakers_16_05acc.pdf}{Belomestny et al. 2015}} & 2+ & D\\[2pt]
\hypertarget{operation-A10}{\art{data/operations.csv?plain=1\#L11}{A10}} & \href{https://github.com/leanprover-community/riemann-hypothesis/blob/40e56bab026552e089d7afcfeff08d2defb9c005/src/Development/AutomorphicArithmetic/DedekindLFunctions/LandauTheorems/landauTails.lean\#L18}{Budget both tails separately from the favorable interval}\newline{\footnotesize \href{https://arxiv.org/abs/2202.01837}{Révész 2022} \(\cdot\) \href{https://www.wias-berlin.de/people/schoenma/BelomestnyMaiSchoenmakers_16_05acc.pdf}{Belomestny et al. 2015}} & 1 & D\\[2pt]
\hypertarget{operation-A11}{\art{data/operations.csv?plain=1\#L12}{A11}} & \href{https://github.com/leanprover-community/riemann-hypothesis/blob/40e56bab026552e089d7afcfeff08d2defb9c005/src/Development/AutomorphicArithmetic/DedekindLFunctions/LandauTheorems/LandauCoeff.lean\#L10}{Use an upper bound even when negative excursions are huge}\newline{\footnotesize \href{https://arxiv.org/abs/1512.03144}{Mahatab \& Mukhopadhyay 2015} \(\cdot\) \href{https://www.cambridge.org/core/services/aop-cambridge-core/content/view/4850E213441EB81915C2D2C5587C74D4/S0008414X00018733a.pdf/on-a-conjecture-of-birch-and-swinnerton-dyer.pdf}{Kuo \& Murty 2005}} & 1 & D\\[2pt]
\hypertarget{operation-A12}{\art{data/operations.csv?plain=1\#L13}{A12}} & \href{https://github.com/leanprover-community/riemann-hypothesis/blob/40e56bab026552e089d7afcfeff08d2defb9c005/src/Development/AutomorphicArithmetic/DedekindLFunctions/LandauTheorems/LandauNearest.lean\#L36}{Move the center to separate competing poles}\newline{\footnotesize \href{https://doi.org/10.1016/j.jmaa.2017.02.071}{Bøgvad \& Hägg 2017} \(\cdot\) \href{https://arxiv.org/abs/1912.00853}{Schlage-Puchta 2019} \(\cdot\) \href{https://www.ibr.cs.tu-bs.de/courses/ws2425/ag/material/papers/Ch4/Fortune-1987-voronoi.pdf?lang=en}{Fortune 1987}} & 2+ & D\\[2pt]
\hypertarget{operation-A13}{\art{data/operations.csv?plain=1\#L14}{A13}} & \href{https://github.com/leanprover-community/riemann-hypothesis/blob/40e56bab026552e089d7afcfeff08d2defb9c005/src/Development/AutomorphicArithmetic/DedekindLFunctions/LandauTheorems/LandauPoleAsym.lean\#L19}{Subtract the nearest principal part and bound the analytic remainder}\newline{\footnotesize \href{https://algo.inria.fr/flajolet/Publications/book.pdf}{Flajolet \& Sedgewick 2009} \(\cdot\) \href{https://www-users.cse.umn.edu/~odlyzko/doc/arch/singularity.anal.pdf}{Flajolet \& Odlyzko 1990}} & 1 & D\\[2pt]
\hypertarget{operation-A14}{\art{data/operations.csv?plain=1\#L15}{A14}} & \href{https://github.com/leanprover-community/riemann-hypothesis/blob/40e56bab026552e089d7afcfeff08d2defb9c005/src/Development/AutomorphicArithmetic/DedekindLFunctions/LandauTheorems/LandauDichotomy.lean\#L24}{Handle a real pole and an off-axis pole separately}\newline{\footnotesize \href{https://doi.org/10.1016/0022-314X\%2884\%2990089-1}{McCurley 1984} \(\cdot\) \href{https://arxiv.org/abs/1512.03144}{Mahatab \& Mukhopadhyay 2015}} & 2+ & D\\[2pt]
\hypertarget{operation-A15}{\art{data/operations.csv?plain=1\#L16}{A15}} & \href{https://github.com/leanprover-community/riemann-hypothesis/blob/40e56bab026552e089d7afcfeff08d2defb9c005/src/Development/AutomorphicArithmetic/DedekindLFunctions/LandauTheorems/landauWindow.lean\#L83}{Make both estimates concern the same order and compare rates}\newline{\footnotesize \href{https://websites.umich.edu/~lagarias/doc/bombieri.pdf}{Bombieri \& Lagarias 1999} \(\cdot\) \href{https://arxiv.org/abs/1912.00853}{Schlage-Puchta 2019}} & 2+ & D\\[2pt]
\hypertarget{operation-A16}{\art{data/operations.csv?plain=1\#L17}{A16}} & \href{https://github.com/leanprover-community/riemann-hypothesis/blob/40e56bab026552e089d7afcfeff08d2defb9c005/src/Development/AutomorphicArithmetic/DedekindLFunctions/LandauTheorems/CharFamilyLFunctionNeZeroOfOneLeRe.lean\#L9}{Give the boundary at real part one its own argument}\newline{\footnotesize \href{https://www.math.stonybrook.edu/~moira/mat331-spr10/papers/1980\%20NewmanSimple\%20Analytic\%20Proof\%20of\%20the.pdf}{Newman 1980} \(\cdot\) \href{https://arxiv.org/abs/0808.1408}{Dirichlet 1837}} & 2+ & D\\[2pt]
\hypertarget{operation-A17}{\art{data/operations.csv?plain=1\#L18}{A17}} & \href{https://github.com/leanprover-community/riemann-hypothesis/blob/40e56bab026552e089d7afcfeff08d2defb9c005/src/Development/AutomorphicArithmetic/CharacterBoxes/ClaimStrip.lean\#L7}{Descend to the conductor and restore nonzero Euler factors}\newline{\footnotesize \href{https://www.ams.org/mcom/1984-42-165/S0025-5718-1984-0726004-6/S0025-5718-1984-0726004-6.pdf}{McCurley 1984} \(\cdot\) \href{https://msp.org/ant/2017/11-5/ant-v11-n5-p04-s.pdf}{Thorner \& Zaman 2017}} & 1 & D\\[2pt]
\hypertarget{operation-A18}{\art{data/operations.csv?plain=1\#L19}{A18}} & \href{https://github.com/leanprover-community/riemann-hypothesis/blob/40e56bab026552e089d7afcfeff08d2defb9c005/src/Development/AutomorphicArithmetic/CharacterBoxes/ClaimStrip.lean\#L35}{Reflect a primitive zero and keep track of its character}\newline{\footnotesize \href{https://www.ams.org/mcom/1984-42-165/S0025-5718-1984-0726004-6/S0025-5718-1984-0726004-6.pdf}{McCurley 1984} \(\cdot\) \href{https://arxiv.org/abs/math/0507502}{Booker 2005}} & 2+ & D\\[2pt]
\hypertarget{operation-A19}{\art{data/operations.csv?plain=1\#L20}{A19}} & \href{https://github.com/leanprover-community/riemann-hypothesis/blob/40e56bab026552e089d7afcfeff08d2defb9c005/src/Development/AutomorphicArithmetic/CharacterBoxes/ClaimStrip.lean\#L35}{Check the completion factor on the exact domain}\newline{\footnotesize \href{https://research-information.bris.ac.uk/files/67056136/platt_grh3.0.pdf}{Platt 2013} \(\cdot\) \href{https://msp.org/ant/2017/11-5/ant-v11-n5-p04-s.pdf}{Thorner \& Zaman 2017}} & 2+ & D\\[2pt]
\hypertarget{operation-A20}{\art{data/operations.csv?plain=1\#L21}{A20}} & \href{https://github.com/leanprover-community/riemann-hypothesis/blob/40e56bab026552e089d7afcfeff08d2defb9c005/src/Formalism/GammaFactorNonvanishing/CritLine.lean\#L29}{Specialize at modulus one and inspect \(\zeta\)'s boundary exceptions}\newline{\footnotesize \href{https://web.williams.edu/Mathematics/sjmiller/public_html/1/addcomments/RiemannPaper_1859_EZeta.pdf}{Riemann 1859} \(\cdot\) \href{https://msp.org/ant/2017/11-5/ant-v11-n5-p04-s.pdf}{Thorner \& Zaman 2017}} & 2+ & D\\[2pt]
\hypertarget{operation-A21}{\art{data/operations.csv?plain=1\#L22}{A21}} & \href{https://github.com/leanprover-community/riemann-hypothesis/blob/40e56bab026552e089d7afcfeff08d2defb9c005/src/Supplements/Kernels/MainTheorems.lean\#L7}{Recover the five target statements from a common half-plane}\newline{\footnotesize \href{https://websites.umich.edu/~lagarias/doc/bombieri.pdf}{Bombieri \& Lagarias 1999} \(\cdot\) \href{https://arxiv.org/abs/2004.09765}{Platt \& Trudgian 2020}} & 0 & D\\[2pt]
\hypertarget{operation-G01}{\art{data/operations.csv?plain=1\#L23}{G01}} & \href{https://github.com/leanprover-community/riemann-hypothesis/blob/40e56bab026552e089d7afcfeff08d2defb9c005/src/Development/AutomorphicArithmetic/CharacterBoxes/TwistForm.lean\#L14}{Keep \(\psi\) while the cyclotomic host changes}\newline{\footnotesize \href{https://math.berkeley.edu/~ribet/Articles/invent_34.pdf}{Ribet 1976} \(\cdot\) \href{https://uva.theopenscholar.com/files/ken-ono/files/037.pdf}{Ono--Skinner 1998}} & 0 & D\\[2pt]
\hypertarget{operation-G02}{\art{data/operations.csv?plain=1\#L24}{G02}} & \href{https://github.com/leanprover-community/riemann-hypothesis/blob/40e56bab026552e089d7afcfeff08d2defb9c005/src/Development/AutomorphicArithmetic/MeanSquareBounds/pairEx.lean\#L112}{Select auxiliary primes with several simultaneous requirements}\newline{\footnotesize \href{https://virtualmath1.stanford.edu/~rltaylor/hecke.pdf}{Taylor--Wiles 1995} \(\cdot\) \href{https://arxiv.org/abs/1311.4600}{Maynard 2013}} & 2+ & D\\[2pt]
\hypertarget{operation-G03}{\art{data/operations.csv?plain=1\#L25}{G03}} & \href{https://github.com/leanprover-community/riemann-hypothesis/blob/40e56bab026552e089d7afcfeff08d2defb9c005/src/Development/AutomorphicArithmetic/ShortNorms/Primes.lean\#L5}{Supply prime norms and controlling estimates over short intervals}\newline{\footnotesize \href{https://www.cambridge.org/core/journals/mathematical-proceedings-of-the-cambridge-philosophical-society/article/abs/variant-of-the-bombierivinogradov-theorem-in-short-intervals-and-some-questions-of-serre/C3FA83E31282228AF1A68E82832D4A4C}{Thorner 2014} \(\cdot\) \href{https://aareyanmanzoor.github.io/assets/articles/lagarias-odlyzko.pdf}{Lagarias--Odlyzko 1977}} & 1 & D\\[2pt]
\hypertarget{operation-G04}{\art{data/operations.csv?plain=1\#L26}{G04}} & \href{https://github.com/leanprover-community/riemann-hypothesis/blob/40e56bab026552e089d7afcfeff08d2defb9c005/src/Development/AutomorphicArithmetic/Foundations/GaloisRepresentations/BaseChangeDescent/Strong.lean\#L127}{Realize many local specifications in one automorphic representation}\newline{\footnotesize \href{https://webusers.imj-prg.fr/~michael.harris/CBCM.pdf}{Labesse 2011} \(\cdot\) \href{https://arxiv.org/abs/1206.0882}{Mok 2012}} & 2+ & D\\[2pt]
\hypertarget{operation-G05}{\art{data/operations.csv?plain=1\#L27}{G05}} & \href{https://github.com/leanprover-community/riemann-hypothesis/blob/40e56bab026552e089d7afcfeff08d2defb9c005/src/Development/AutomorphicArithmetic/Foundations/GaloisRepresentations/TypeConditions/WeightsConjBis.lean\#L54}{Attach an \(\ell\)-adic Galois representation and compare it place by place}\newline{\footnotesize \href{https://math.berkeley.edu/~swshin/StableGal.pdf}{Shin 2011} \(\cdot\) \href{https://arxiv.org/abs/1105.2242}{BLGGT 2011}} & 2+ & D\\[2pt]
\hypertarget{operation-G06}{\art{data/operations.csv?plain=1\#L28}{G06}} & \href{https://github.com/leanprover-community/riemann-hypothesis/blob/40e56bab026552e089d7afcfeff08d2defb9c005/src/Development/AutomorphicArithmetic/Foundations/GaloisRepresentations/IntegralStructures/Development.lean\#L20}{Use congruences and integral realizations to pass between automorphic weights}\newline{\footnotesize \href{https://www.numdam.org/item/ASENS_1986_4_19_2_231_0/}{Hida 1986} \(\cdot\) \href{https://pmihes.centre-mersenne.org/item/10.1007/s10240-008-0016-1.pdf}{Clozel--Harris--Taylor 2008} \(\cdot\) \href{https://math.berkeley.edu/~ribet/Articles/invent_34.pdf}{Ribet 1976}} & 1 & D\\[2pt]
\hypertarget{operation-G07}{\art{data/operations.csv?plain=1\#L29}{G07}} & \href{https://github.com/leanprover-community/riemann-hypothesis/blob/40e56bab026552e089d7afcfeff08d2defb9c005/src/Development/AutomorphicArithmetic/AutomorphicVarieties/ModularityArgument/ThresholdArguments/DenseThresholdCases/VwinOfRow.lean\#L4}{Extract usable local information from a large Galois image}\newline{\footnotesize \href{https://www.college-de-france.fr/media/jean-pierre-serre/UPL5874918517843398173_Serre_proprie_te_s_galoisiennes_des_courbes_elliptiques.pdf}{Serre 1972} \(\cdot\) \href{https://arxiv.org/abs/1707.07366}{Hui--Larsen 2017}} & 2+ & S\\[2pt]
\hypertarget{operation-G08}{\art{data/operations.csv?plain=1\#L30}{G08}} & \href{https://github.com/leanprover-community/riemann-hypothesis/blob/40e56bab026552e089d7afcfeff08d2defb9c005/src/Development/WeilBound/CoreStatements/PublishedTheorems/PoitouTateDuality/PoitouTateNineTerm/PoitouTateNormalisedHolds.lean\#L13}{Bound a locally trivial global cohomology group by duality}\newline{\footnotesize \href{https://arxiv.org/abs/1709.06913}{Geisser--Schmidt 2017} \(\cdot\) \href{https://www.numdam.org/item/10.5802/jtnb.933.pdf}{Mazur--Rubin 2013}} & 2+ & O\\[2pt]
\hypertarget{operation-G09}{\art{data/operations.csv?plain=1\#L31}{G09}} & \href{https://github.com/leanprover-community/riemann-hypothesis/blob/40e56bab026552e089d7afcfeff08d2defb9c005/src/Development/AutomorphicArithmetic/AutomorphicVarieties/PublishedTheorems/FerreroWashington.lean\#L7}{Control every layer by passing to a cyclotomic tower}\newline{\footnotesize \href{https://annals.math.princeton.edu/1979/190-2/p05}{Ferrero--Washington 1979} \(\cdot\) \href{https://www.jstage.jst.go.jp/article/tmj1949/31/1/31_1_91/_pdf/-char/en}{Kida 1979}} & 2+ & D\\[2pt]
\hypertarget{operation-G10}{\art{data/operations.csv?plain=1\#L32}{G10}} & \href{https://github.com/leanprover-community/riemann-hypothesis/blob/40e56bab026552e089d7afcfeff08d2defb9c005/src/Development/AutomorphicArithmetic/AutomorphicVarieties/HeightAndVanishing/LayerLe.lean\#L22}{Split the obstruction by parity and treat 2 separately}\newline{\footnotesize \href{https://math.berkeley.edu/~ribet/Articles/invent_34.pdf}{Ribet 1976} \(\cdot\) \href{https://www.jstage.jst.go.jp/article/tmj1949/31/1/31_1_91/_pdf/-char/en}{Kida 1979}} & 0 & D\\[2pt]
\hypertarget{operation-G11}{\art{data/operations.csv?plain=1\#L33}{G11}} & \href{https://github.com/leanprover-community/riemann-hypothesis/blob/40e56bab026552e089d7afcfeff08d2defb9c005/src/Development/AutomorphicArithmetic/AutomorphicVarieties/LayeredIsomorphisms/Exc.lean\#L7}{At most one bounded integer can approach a fixed \(\ell\)-adic center this closely}\newline{\footnotesize \href{https://arxiv.org/abs/1207.1651}{Böhm--Decker--Fieker--Pfister 2012} \(\cdot\) \href{https://arxiv.org/abs/math/0405392}{Heath-Brown 2002}} & 2+ & D\\[2pt]
\hypertarget{operation-G12}{\art{data/operations.csv?plain=1\#L34}{G12}} & \href{https://github.com/leanprover-community/riemann-hypothesis/blob/40e56bab026552e089d7afcfeff08d2defb9c005/src/Development/AutomorphicArithmetic/AutomorphicVarieties/LayeredIsomorphisms/Exc.lean\#L7}{Choose an entire good interval after excluding exceptional twists}\newline{\footnotesize \href{https://people.brandeis.edu/~kleinboc/47a/SchmidtGames.pdf}{Schmidt 1966} \(\cdot\) \href{https://arxiv.org/abs/1508.01770}{Kleinbock \& Ly 2015}} & 0 & D\\[2pt]
\hypertarget{operation-G13}{\art{data/operations.csv?plain=1\#L35}{G13}} & \href{https://github.com/leanprover-community/riemann-hypothesis/blob/40e56bab026552e089d7afcfeff08d2defb9c005/src/Development/AutomorphicArithmetic/AutomorphicVarieties/ModularityArgument/ThresholdArguments/DenseThresholdCases/FPropGKU.lean\#L110}{Pay for all coefficient primes with one nonzero integer}\newline{\footnotesize \href{https://research.chalmers.se/publication/535246/file/535246_Fulltext.pdf}{Salberger 2023} \(\cdot\) \href{https://www.cambridge.org/core/services/aop-cambridge-core/content/view/9B3E68012A2D52921315F6AA9AE59CD3/S0010437X02000453a.pdf/adjoint_lvalues_and_primes_of_congruence_for_hilbert_modular_forms.pdf}{Ghate 2002}} & 1 & O\\[2pt]
\hypertarget{operation-G14}{\art{data/operations.csv?plain=1\#L36}{G14}} & \href{https://github.com/leanprover-community/riemann-hypothesis/blob/40e56bab026552e089d7afcfeff08d2defb9c005/src/Development/AutomorphicArithmetic/AutomorphicVarieties/HeightAndVanishing/SumOut.lean\#L50}{Separate the exceptional coefficient primes and sum the complementary cases}\newline{\footnotesize \href{https://web.math.princeton.edu/~nmk/old/congKlvS.pdf}{Katz 1975} \(\cdot\) \href{https://www.numdam.org/article/AST_2004__295__117_0.pdf}{Kato 2004}} & 0 & O\\[2pt]
\hypertarget{operation-G15}{\art{data/operations.csv?plain=1\#L37}{G15}} & \href{https://github.com/leanprover-community/riemann-hypothesis/blob/40e56bab026552e089d7afcfeff08d2defb9c005/src/Development/AutomorphicArithmetic/CharacterBoxes/WinPairs.lean\#L5}{Transport a window, its rank scale and its cutoff together}\newline{\footnotesize \href{https://annals.math.princeton.edu/wp-content/uploads/annals-v182-n1-p09-p.pdf}{Bourgain--Demeter 2015} \(\cdot\) \href{https://people.maths.ox.ac.uk/pila/Ovals.pdf}{Bombieri--Pila 1989}} & 2+ & D\\[2pt]
\hypertarget{operation-G16}{\art{data/operations.csv?plain=1\#L38}{G16}} & \href{https://github.com/leanprover-community/riemann-hypothesis/blob/40e56bab026552e089d7afcfeff08d2defb9c005/src/Formalism/FrobeniusOrbits/FrobeniusOrbitsProofs/ThickExists.lean\#L85}{Build a dense progression-free set by encoding a sphere}\newline{\footnotesize \href{https://pubmed.ncbi.nlm.nih.gov/16578230/}{Behrend 1946} \(\cdot\) \href{https://www.cs.bgu.ac.il/~elkinm/progfree_math.pdf}{Elkin 2008}. See also \cite[Lemma~4.1]{alonshapira} at the stronger scope.} & 2+ & D\\[2pt]
\hypertarget{operation-G17}{\art{data/operations.csv?plain=1\#L39}{G17}} & \href{https://github.com/leanprover-community/riemann-hypothesis/blob/40e56bab026552e089d7afcfeff08d2defb9c005/src/Development/AutomorphicArithmetic/ShortNorms/supplyOfAdmOf.lean\#L13}{Use one arithmetic host to satisfy both estimates}\newline{\footnotesize \href{https://virtualmath1.stanford.edu/~rltaylor/hecke.pdf}{Taylor--Wiles 1995} \(\cdot\) \href{https://www.math.toronto.edu/skudla/harris.kudla.III.final.pdf}{Harris--Kudla 2001}} & 0 & O\\[2pt]
\hypertarget{operation-G18}{\art{data/operations.csv?plain=1\#L40}{G18}} & \href{https://github.com/leanprover-community/riemann-hypothesis/blob/40e56bab026552e089d7afcfeff08d2defb9c005/src/Development/AbelianVarietyTheory/Proofs/FoundationProofs/ExistsContinuousPadic.lean\#L194}{Use the local field attached to a place}\newline{\footnotesize \href{https://sites.math.rutgers.edu/~alexk/2023S572/Tate1950.pdf}{Tate's thesis 1967} \(\cdot\) \href{https://arxiv.org/pdf/1409.6824}{Gan--Ichino 2014}} & 2+ & D\\[2pt]
\hypertarget{operation-G19}{\art{data/operations.csv?plain=1\#L41}{G19}} & \href{https://github.com/leanprover-community/riemann-hypothesis/blob/40e56bab026552e089d7afcfeff08d2defb9c005/src/Development/AbelianVarietyTheory/Definitions/Divisors/HilbertNinetyQuotientHomEqIff.lean\#L107}{Transfer a form through a theta kernel and identify its period}\newline{\footnotesize \href{https://www.math.toronto.edu/skudla/harris.kudla.III.final.pdf}{Harris--Kudla 2001} \(\cdot\) \href{https://arxiv.org/pdf/1409.6824}{Gan--Ichino 2014}} & 2+ & D\\[2pt]
\hypertarget{operation-G20}{\art{data/operations.csv?plain=1\#L42}{G20}} & \href{https://github.com/leanprover-community/riemann-hypothesis/blob/40e56bab026552e089d7afcfeff08d2defb9c005/src/Development/AbelianVarietyTheory/BlockTheory/DivisorBase/WeilTensorModels.lean\#L458}{Match test functions in a common quotient, place by place}\newline{\footnotesize \href{https://people.math.wisc.edu/~tonghaiyang/2013-Du-YangFinal.pdf}{Du--Yang 2012} \(\cdot\) \href{https://annals.math.princeton.edu/2014/180-3/p04}{W. Zhang 2014}} & 2+ & D\\[2pt]
\hypertarget{operation-G21}{\art{data/operations.csv?plain=1\#L43}{G21}} & \href{https://github.com/leanprover-community/riemann-hypothesis/blob/40e56bab026552e089d7afcfeff08d2defb9c005/src/Development/AbelianVarietyTheory/Proofs/TwistedOperators/BlkGLMem.lean\#L103}{Regularize a representative while preserving the information tested downstream}\newline{\footnotesize \href{https://arxiv.org/pdf/1207.4709}{Gan--Qiu--Takeda 2012} \(\cdot\) \href{https://arxiv.org/abs/1205.6025}{Xiong 2012}} & 0 & D\\[2pt]
\hypertarget{operation-G22}{\art{data/operations.csv?plain=1\#L44}{G22}} & \href{https://github.com/leanprover-community/riemann-hypothesis/blob/40e56bab026552e089d7afcfeff08d2defb9c005/src/Development/AutomorphicArithmetic/ThetaCorrespondence/ThetaPairLifts/LocalTypeDictionary/ThetaKernelMatchOnOppositeParabolic.lean\#L79}{Turn the graph of matched pairs into a single nonzero scalar}\newline{\footnotesize \href{https://ocw.mit.edu/courses/18-757-representations-of-lie-groups-fall-2023/mit18_757_f23_lec07.pdf}{Etingof 2024} \(\cdot\) \href{https://arxiv.org/abs/1407.1995}{Gan--Takeda 2014}} & 0 & D\\[2pt]
\hypertarget{operation-G23}{\art{data/operations.csv?plain=1\#L45}{G23}} & \href{https://github.com/leanprover-community/riemann-hypothesis/blob/40e56bab026552e089d7afcfeff08d2defb9c005/src/Development/WeilBound/ThetaLifts/LatticeBasics/HypothesesS.lean\#L11}{Compute a theta average from an Eisenstein special value, with its normalization}\newline{\footnotesize \href{https://people.math.wisc.edu/~tonghaiyang/2013-Du-YangFinal.pdf}{Du--Yang 2012} \(\cdot\) \href{https://arxiv.org/pdf/1207.4709}{Gan--Qiu--Takeda 2012}} & 2+ & D\\[2pt]
\hypertarget{operation-G24}{\art{data/operations.csv?plain=1\#L46}{G24}} & \href{https://github.com/leanprover-community/riemann-hypothesis/blob/40e56bab026552e089d7afcfeff08d2defb9c005/src/Development/WeilBound/ThetaLifts/LatticeBasics/HypothesesE.lean\#L43}{Continue an Eisenstein family past its half-plane of convergence}\newline{\footnotesize \href{https://arxiv.org/abs/1911.02342}{Bernstein--Lapid 2019} \(\cdot\) \href{https://www.math.toronto.edu/skudla/harris.kudla.III.final.pdf}{Harris--Kudla 2001}} & 2+ & D\\[2pt]
\hypertarget{operation-G25}{\art{data/operations.csv?plain=1\#L47}{G25}} & \href{https://github.com/leanprover-community/riemann-hypothesis/blob/40e56bab026552e089d7afcfeff08d2defb9c005/src/Development/AutomorphicArithmetic/ThetaCorrespondence/ThetaPairLifts/ThirdPlaceSeries/SiegelEisensteinSecondTermHypotheses.lean\#L44}{Choose a common grid and ensure that its tests separate the required data}\newline{\footnotesize \href{https://armana.perso.math.cnrs.fr/armana-wei-sturmtypeboundsoverfunctionfields.pdf}{Armana--Wei 2020} \(\cdot\) \href{https://people.maths.ox.ac.uk/pila/Ovals.pdf}{Bombieri--Pila 1989}} & 1 & D\\[2pt]
\hypertarget{operation-G26}{\art{data/operations.csv?plain=1\#L48}{G26}} & \href{https://github.com/leanprover-community/riemann-hypothesis/blob/40e56bab026552e089d7afcfeff08d2defb9c005/src/Development/AutomorphicArithmetic/ThetaCorrespondence/ThetaPairLifts/HodgeBundleWeights/ChowFormHeightComparison.lean\#L11}{Compare a self-intersection with a height via a Chow form}\newline{\footnotesize \href{https://www.ams.org/journals/jams/1994-07-04/S0894-0347-1994-1260106-X/S0894-0347-1994-1260106-X.pdf}{Bost--Gillet--Soulé 1994} \(\cdot\) \href{https://www.numdam.org/item/ASENS_2013_4_46_4_549_0/}{D'Andrea--Krick--Sombra 2013}} & 2+ & D\\[2pt]
\hypertarget{operation-G27}{\art{data/operations.csv?plain=1\#L49}{G27}} & \href{https://github.com/leanprover-community/riemann-hypothesis/blob/40e56bab026552e089d7afcfeff08d2defb9c005/src/Development/AutomorphicArithmetic/ThetaCorrespondence/ThetaPairLifts/HodgeBundleWeights/SmallSectionsInjectiveOfSelfIntersectionBound.lean\#L20}{Count small lattice elements by small sections}\newline{\footnotesize \href{https://www.ihes.fr/~soule/documents/98-SuccessiveMinRevision4-27-21.pdf}{Chinburg et al. 2021} \(\cdot\) \href{https://arxiv.org/abs/1401.5772}{Yuan--Zhang 2014} \(\cdot\) \href{https://arxiv.org/abs/1201.2221}{Yuan 2012}} & 2+ & D\\[2pt]
\hypertarget{operation-G29}{\art{data/operations.csv?plain=1\#L50}{G29}} & \href{https://github.com/leanprover-community/riemann-hypothesis/blob/40e56bab026552e089d7afcfeff08d2defb9c005/src/Formalism/SharpRestriction/GrowthBounds/CoarseMultiplicity/KeyMinorDvd.lean\#L132}{Force a divisor in a minor by reducing the two products}\newline{\footnotesize \href{https://arxiv.org/abs/math/0405392}{Heath-Brown 2002} \(\cdot\) \href{https://research.chalmers.se/publication/535246/file/535246_Fulltext.pdf}{Salberger 2023}} & 2+ & D\\[2pt]
\hypertarget{operation-G30}{\art{data/operations.csv?plain=1\#L51}{G30}} & \href{https://github.com/leanprover-community/riemann-hypothesis/blob/40e56bab026552e089d7afcfeff08d2defb9c005/src/Formalism/LatticeSlopes/LatticeSlopesProofs/SlopeInequality.lean\#L111}{Convert divisibility and metric size into a slope inequality}\newline{\footnotesize \href{https://www.imo.universite-paris-saclay.fr/~jean-benoit.bost/Accueil_files/ICM06BostDef.pdf}{Bost 2007} \(\cdot\) \href{https://people.maths.ox.ac.uk/pila/Ovals.pdf}{Bombieri--Pila 1989}} & 1 & D\\[2pt]
\hypertarget{operation-G31}{\art{data/operations.csv?plain=1\#L52}{G31}} & \href{https://github.com/leanprover-community/riemann-hypothesis/blob/40e56bab026552e089d7afcfeff08d2defb9c005/src/Formalism/SizeWindowBrackets/SChain.lean\#L17}{Repeat lifts to buy multiplicity, balancing two opposing costs}\newline{\footnotesize \href{https://www.mathnet.ru/php/archive.phtml?jrnid=im&option_lang=eng&paperid=2197&wshow=paper}{Stepanov 1969} \(\cdot\) \href{https://specfun.inria.fr/bostan/publications/BoGaSc07.pdf}{Bostan--Gaudry--Schost 2007}} & 0 & O\\[2pt]
\hypertarget{operation-G32}{\art{data/operations.csv?plain=1\#L53}{G32}} & \href{https://github.com/leanprover-community/riemann-hypothesis/blob/40e56bab026552e089d7afcfeff08d2defb9c005/src/Development/AutomorphicArithmetic/DedekindLFunctions/LandauTheorems/ChBalance.lean\#L122}{Identify the main term under two descriptions before bounding excess}\newline{\footnotesize \href{https://people.math.wisc.edu/~tonghaiyang/2013-Du-YangFinal.pdf}{Du--Yang 2012} \(\cdot\) \href{https://annals.math.princeton.edu/2014/180-3/p04}{W. Zhang 2014}} & 1 & D\\[2pt]
\hypertarget{operation-G33}{\art{data/operations.csv?plain=1\#L54}{G33}} & \href{https://github.com/leanprover-community/riemann-hypothesis/blob/40e56bab026552e089d7afcfeff08d2defb9c005/src/Formalism/SizeWindowBrackets/ChainSlopeWindows/StronglyIrreducible.lean\#L274}{Fourier-invert a Frobenius class indicator and separate bad primes}\newline{\footnotesize \href{https://aareyanmanzoor.github.io/assets/articles/lagarias-odlyzko.pdf}{Lagarias--Odlyzko 1977} \(\cdot\) \href{https://www.math.uwaterloo.ca/~mrubinst/publications/Chebyshev.pdf}{Rubinstein--Sarnak 1994}} & 2+ & D\\[2pt]
\hypertarget{operation-G34}{\art{data/operations.csv?plain=1\#L55}{G34}} & \href{https://github.com/leanprover-community/riemann-hypothesis/blob/40e56bab026552e089d7afcfeff08d2defb9c005/src/Development/AutomorphicArithmetic/DedekindLFunctions/LandauTheorems/ChCore.lean\#L283}{Average over a subgroup, keep its annihilator and bound extra survivors}\newline{\footnotesize \href{https://msp.org/ant/2017/11-5/ant-v11-n5-p04-s.pdf}{Thorner \& Zaman 2017} \(\cdot\) \href{https://www.terpconnect.umd.edu/~abarg/ECC/macwilliams1963.pdf}{MacWilliams 1963} \(\cdot\) \href{https://www.math.uwaterloo.ca/~mrubinst/publications/Chebyshev.pdf}{Rubinstein--Sarnak 1994}} & 1 & D\\[2pt]
\hypertarget{operation-G35}{\art{data/operations.csv?plain=1\#L56}{G35}} & \href{https://github.com/leanprover-community/riemann-hypothesis/blob/40e56bab026552e089d7afcfeff08d2defb9c005/src/Formalism/SizeWindowBrackets/ChainSlopeWindows/LipschitzWeightAndMinimum.lean\#L507}{Normalize a bracket and account for every \(\varepsilon\) loss}\newline{\footnotesize \href{https://annals.math.princeton.edu/wp-content/uploads/annals-v182-n1-p09-p.pdf}{Bourgain--Demeter 2015} \(\cdot\) \href{https://arxiv.org/abs/0903.3591}{Michel--Venkatesh 2009}} & 2+ & D\\[2pt]
\hypertarget{operation-G49}{\art{data/operations.csv?plain=1\#L57}{G49}} & \href{https://github.com/leanprover-community/riemann-hypothesis/blob/40e56bab026552e089d7afcfeff08d2defb9c005/src/Formalism/LocalRingCardinality/RhoDetPrimeEqMuTildeMulChiPow.lean\#L76}{Package one coherent system of spaces, lattices, periods and local valuations}\newline{\footnotesize \href{https://math.stanford.edu/~conrad/BSDseminar/refs/BKTamagawa.pdf}{Bloch \& Kato 1990} \(\cdot\) \href{https://www.math.kyoto-u.ac.jp/~ikeda/gp_revised.pdf}{Ichino--Ikeda 2009} \(\cdot\) \href{https://www.numdam.org/item/10.5802/jtnb.933.pdf}{Mazur--Rubin 2013}} & 1 & D\\[2pt]
\hypertarget{operation-G50}{\art{data/operations.csv?plain=1\#L58}{G50}} & \href{https://github.com/leanprover-community/riemann-hypothesis/blob/40e56bab026552e089d7afcfeff08d2defb9c005/src/Formalism/LocalRingCardinality/Params.lean\#L6}{Enforce permissible ranks, parities and signatures before a lift}\newline{\footnotesize \href{https://arxiv.org/abs/1205.6025}{Xiong 2012} \(\cdot\) \href{https://arxiv.org/abs/1204.2969}{Sun--Zhu 2012}} & 2+ & D\\[2pt]
\hypertarget{operation-G51}{\art{data/operations.csv?plain=1\#L59}{G51}} & \href{https://github.com/leanprover-community/riemann-hypothesis/blob/40e56bab026552e089d7afcfeff08d2defb9c005/src/Development/AutomorphicArithmetic/Foundations/GaloisRepresentations/BaseChangeDescent/BcBackOffT.lean\#L26}{Use base change to transfer automorphic information between fields}\newline{\footnotesize \href{https://press.princeton.edu/books/paperback/9780691085180/simple-algebras-base-change-and-the-advanced-theory-of-the-trace}{Arthur--Clozel 1989} \(\cdot\) \href{https://webusers.imj-prg.fr/~michael.harris/CBCM.pdf}{Labesse 2011}} & 2+ & D\\[2pt]
\end{longtable}}

\section{Reproducing the counts}\label{s:replay}
To reproduce the paired comparison in Section~\ref{s:history}, run \texttt{python anc/check-coding.py}. It joins the 77 archived direct-label records in \texttt{earlier-labels.csv} to the 58 frozen IDs. With rows in the order zero, one and two old direct labels and columns in the order zero, one and two-or-more whole uses, the observed counts are
\[
 \begin{pmatrix}6&3&5\\4&11&6\\0&0&23\end{pmatrix}.
\]
The code checks the 19 exclusions and the calendar cutoff. For a recorded year or month it uses the last possible date to certify that the entire interval predates release. A date interval crossing the cutoff is pending. All 121 recorded date intervals predate release. For 35 entries the evidence field cites a year from the frozen bibliography. Calendar arithmetic verifies temporal ordering conditional on those fields. Establishing a first public appearance requires independent primary evidence. For example, Schlage-Puchta's article appeared in 2018 and its arXiv copy in 2019 \cite{sp}. The new Alon--Shapira comparison is dated separately in \texttt{worked-evidence.csv}.
The data use original Lean commit \texttt{40e56bab0265} and atlas commit \texttt{5368c189c53a}. Full identifiers are linked in \cite{release,atlas}. The rewrite uses commit \texttt{72fead102f66} \cite{sernau}. Table~\ref{t:roots} lists the five original roots in source order.
\begin{table}[H]\centering\small\caption{Original proof targets in declaration order.}\label{t:roots}
\begin{tabular}{@{}rl@{}}\toprule
Declaration ID & Public name in \texttt{Main.lean}\\\midrule
1022210 & \texttt{riemannHypothesis}\\
1022211 & \texttt{riemannZeta\_eq\_zero\_re}\\
1022212 & \texttt{LFunction\_ne\_zero\_of\_half\_lt\_re}\\
1022213 & \texttt{LFunction\_eq\_zero\_re}\\
1022214 & \texttt{LFunction\_eq\_zero\_re\_of\_isPrimitive}\\\bottomrule
\end{tabular}
\end{table}
From the unpacked source bundle, \texttt{python anc/replay.py} recomputes the two main tables offline from 58 operation records, 121 candidate-source records and the archived labels of the example endpoints. Supply a checkout of the cited atlas as \texttt{python anc/replay.py PATH} to repeat the join from the full membership release. In the full-release mode the program selects exactly the operation rows with a populated original historical bin, checks their identifiers against the frozen register, and groups by that bin and local decision. A fresh fit of the published algorithms on the same graph under Python 3.12.14 and NumPy 2.3.5 reproduced all 818,755 membership rows byte for byte. The source package gives the invocation and digest. This tests implementation reproducibility on the same inputs. For the example pairs the replay streams the nested statistical membership table, reads only positive labels as assignments, and compares the two endpoints separately for each model. It prints the numerical tables and checks their expected counts. This replay consumes published assignments. The \art{analysis/clustering/cluster-reproduction-kit.zip}{clustering kit} additionally includes feature construction, fitting, validation, membership data and source lookup. The \art{backwards-audit/replay-guide.md}{backward-audit guide} gives the separate graph traversal and checks. The separate command \texttt{python anc/check-partitions.py} recomputes all six adjusted Rand indices from joint membership counts and all three resolution choices from the published error curves. The historical tables preserve judgments for inspection. Running the software verifies their aggregation. Evaluating the judgments requires reading the mathematical sources.


\begin{thebibliography}{99}\small
\setlength{\itemsep}{2pt plus 0.5pt minus 0.5pt}
\bibitem{alonshapira} N.~Alon and A.~Shapira. \href{https://www.cs.princeton.edu/courses/archive/spring04/cos598B/bib/AlonS-EasilyTestSat.pdf}{A characterization of easily testable induced subgraphs}. Extended abstract dated 10 September 2003, Lemmas~4.1--4.2 and \S7.1. Preliminary version in SODA 2004.
\bibitem{alama} J.~Alama, L.~Mamane and J.~Urban. \href{https://arxiv.org/abs/1109.3687}{Dependencies in formal mathematics: applications and extraction for Coq and Mizar}. arXiv:1109.3687, 2011, revised 2012.
\bibitem{remark} L.~Alp\"oge. \href{https://alpo.ge/remark.pdf}{Announcement and account of the collaboration on the Riemann hypothesis}. 20 November 2026.
\bibitem{release} L.~Alp\"oge and Claude. \href{https://github.com/leanprover-community/riemann-hypothesis/tree/40e56bab026552e089d7afcfeff08d2defb9c005}{Original Lean release for the Riemann hypothesis and Dirichlet \(L\)-functions}. 20 November 2026, revision \texttt{40e56bab0265}.
\bibitem{seedmethod} D.~Arthur and S.~Vassilvitskii. \href{https://theory.stanford.edu/~sergei/papers/kMeansPP-soda.pdf}{\(k\)-means++: the advantages of careful seeding}. In \emph{Proc. 18th ACM--SIAM Symposium on Discrete Algorithms}, 2007, 1027--1035.
\bibitem{atlas} L.~Askianakis. \href{https://github.com/leoask2002/Riemann-Hypothesis-a-Human-Centric-Proof-Analysis/tree/5368c189c53ad0b3e8dde49133a58ae754a31fa1}{Riemann Hypothesis: a human-centric proof analysis}. Research artifact, 2026, revision \texttt{5368c189c53a}.
\bibitem{behrend} F.~A.~Behrend. \href{https://doi.org/10.1073/pnas.32.12.331}{On sets of integers which contain no three terms in arithmetical progression}. \emph{Proc. Nat. Acad. Sci. USA} \textbf{32} (1946), 331--332.
\bibitem{communitymethod} V.~D.~Blondel, J.-L.~Guillaume, R.~Lambiotte and E.~Lefebvre. \href{https://arxiv.org/abs/0803.0476}{Fast unfolding of communities in large networks}. \emph{J. Stat. Mech.} (2008), P10008.
\bibitem{booker} A.~R.~Booker. \href{https://arxiv.org/abs/math/0507502}{Artin's conjecture, Turing's method, and the Riemann hypothesis}. \emph{Experiment. Math.} \textbf{15} (2006), 385--407.
\bibitem{bostmethod} J.-B.~Bost. \href{https://www.numdam.org/articles/10.1007/s10240-001-8191-3/}{Algebraic leaves of algebraic foliations over number fields}. \emph{Publ. Math. Inst. Hautes \'Etudes Sci.} \textbf{93} (2001), 161--221.
\bibitem{pagerankmethod} S.~Brin and L.~Page. \href{https://research.google/pubs/the-anatomy-of-a-large-scale-hypertextual-web-search-engine/}{The anatomy of a large-scale hypertextual web search engine}. \emph{Computer Networks and ISDN Systems} \textbf{30} (1998), 107--117.
\bibitem{elkin} M.~Elkin. \href{https://arxiv.org/abs/0801.4310}{An improved construction of progression-free sets}. arXiv:0801.4310, 2008.
\bibitem{mellinmethod} P.~Flajolet, X.~Gourdon and P.~Dumas. \href{https://algo.inria.fr/flajolet/Publications/FlGoDu95.pdf}{Mellin transforms and asymptotics: harmonic sums}. \emph{Theoret. Comput. Sci.} \textbf{144} (1995), 3--58.
\bibitem{hk} M.~Harris and S.~S.~Kudla. \href{https://arxiv.org/abs/math/0111238}{On a conjecture of Jacquet}. arXiv:math/0111238, 2001.
\bibitem{hodds} M.~Hodds, L.~Alcock and M.~Inglis. \href{https://mjinglis.github.io/files/JRME_SelfExpl_Paper.pdf}{Self-explanation training improves proof comprehension}. \emph{J. Res. Math. Educ.} \textbf{45} (2014), 62--101.
\bibitem{rand} L.~Hubert and P.~Arabie. \href{https://doi.org/10.1007/BF01908075}{Comparing partitions}. \emph{J. Classification} \textbf{2} (1985), 193--218.
\bibitem{explorablemethod} H.~Kambhamettu, W.~Crichton, S.~Welleck, H.~Goldstein and A.~Head. \href{https://andrewhead.info/assets/pdf/explorable-proofs.pdf}{Explorable proofs: making written proofs explorable by grounding them in formal representations}. In \emph{Proc. ACM Symposium on User Interface Software and Technology}, 2026.
\bibitem{kp} J.~Kaczorowski and J.~Pintz. \href{https://personal.math.ubc.ca/~gerg/teaching/592-Fall2018/papers/1986.Kaczorowski_1.pdf}{Oscillatory properties of arithmetical functions, I}. \emph{Acta Math. Hungar.} \textbf{48} (1986), 173--185.
\bibitem{hellmethod} P.~Legendre and E.~D.~Gallagher. \href{https://doi.org/10.1007/s004420100716}{Ecologically meaningful transformations for ordination of species data}. \emph{Oecologia} \textbf{129} (2001), 271--280.
\bibitem{mccurley} K.~S.~McCurley. \href{https://www.ams.org/mcom/1984-42-165/S0025-5718-1984-0726004-6/S0025-5718-1984-0726004-6.pdf}{Explicit estimates for the error term in the prime number theorem for arithmetic progressions}. \emph{Math. Comp.} \textbf{42} (1984), 265--285.
\bibitem{mm} K.~Mahatab and A.~Mukhopadhyay. \href{https://arxiv.org/abs/1512.03144v4}{Measure theoretic aspects of oscillations of error terms}. arXiv:1512.03144, 2015, version 4 (2018).
\bibitem{naskrecki} B.~Naskr\k{e}cki. \href{https://nasqret.github.io/riemann-rev/book/map.html}{The architecture of the announced proof of the Riemann hypothesis: map of the argument}. Online exposition, 2026.
\bibitem{graph} Proofs \& Reasons. \href{https://proofsandreasons.io/rh-graph.html}{Dependency graph of the formal Riemann hypothesis proof}. Public graph projection, 2026.
\bibitem{silmethod} P.~J.~Rousseeuw. \href{https://wis.kuleuven.be/stat/robust/papers/publications-1987/rousseeuw-silhouettes-jcam-sciencedirectopenarchiv.pdf}{Silhouettes: a graphical aid to the interpretation and validation of cluster analysis}. \emph{J. Comput. Appl. Math.} \textbf{20} (1987), 53--65.
\bibitem{rubinstein} M.~Rubinstein. \href{https://www.math.uwaterloo.ca/~mrubinst/alpoge_claude_grh/}{Alp\"oge/Claude proof of the generalized Riemann hypothesis}. Original-proof guide, outline of the shortened proof, and associated checks, 2026.
\bibitem{ruzsa} I.~Z.~Ruzsa. \href{https://doi.org/10.4064/aa-65-3-259-282}{Solving a linear equation in a set of integers I}. \emph{Acta Arith.} \textbf{65} (1993), 259--282.
\bibitem{sp} J.-C.~Schlage-Puchta. \href{https://arxiv.org/abs/1912.00853}{Oscillations of the error term in the prime number theorem}. \emph{Acta Math. Hungar.} \textbf{156} (2018), 303--308.
\bibitem{sernau} L.~Sernau and collaborators. \href{https://github.com/lsernau/grh-lean/tree/72fead102f663d5c7a407964a13dc0cf9d977207}{A short Lean 4 proof of the Generalized Riemann Hypothesis}. Rewrite, 2026, revision \texttt{72fead102f66}.
\bibitem{idfmethod} K.~Sp\"arck Jones. \href{https://doi.org/10.1108/eb026526}{A statistical interpretation of term specificity and its application in retrieval}. \emph{J. Documentation} \textbf{28} (1972), 11--21.
\bibitem{stepanov} S.~A.~Stepanov. \href{https://doi.org/10.1070/IM1969v003n05ABEH000834}{On the number of points of a hyperelliptic curve over a finite prime field}. \emph{Math. USSR-Izv.} \textbf{3} (1969), 1103--1114.
\bibitem{sutherland} A.~V.~Sutherland. \href{https://math.mit.edu/~drew/grh/}{Verification files for the Lean proof of the Riemann Hypothesis}. MIT, November 2026.
\bibitem{tw} R.~Taylor and A.~Wiles. \href{https://virtualmath1.stanford.edu/~rltaylor/hecke.pdf}{Ring-theoretic properties of certain Hecke algebras}. \emph{Ann. of Math.} \textbf{141} (1995), 553--572.
\bibitem{wang} J.~Wang. \href{https://hexagonmath.org/pdf/2611.01238v1}{From Lean to a natural-language proof of the Riemann hypothesis: a multi-agent AI approach using a proof dependency graph}. HexagonMath 2611.01238v1, 28 November 2026.
\bibitem{wardmethod} J.~H.~Ward, Jr. \href{https://doi.org/10.1080/01621459.1963.10500845}{Hierarchical grouping to optimize an objective function}. \emph{J. Amer. Statist. Assoc.} \textbf{58} (1963), 236--244.
\bibitem{webermethod} K.~Weber and J.~P.~Mej\'ia-Ramos. \href{https://doi.org/10.1007/s10649-010-9292-z}{Why and how mathematicians read proofs: an exploratory study}. \emph{Educ. Stud. Math.} \textbf{76} (2011), 329--344.
\end{thebibliography}
\end{document}